\documentclass[a4paper,11pt,reqno]{amsart}
\usepackage{amsmath}
\usepackage{amssymb}
\usepackage{amsfonts}
\usepackage{graphicx}
\usepackage{mathtools}
\usepackage[colorlinks]{hyperref}

\renewcommand\eqref[1]{(\ref{#1})} 
\graphicspath{ {images/} }
\title[Stability of Poincar\'e-Hardy inequality] {Quantitative stability for Poincar\'e-Hardy inequalities on Cartan-Hadamard manifolds}

\author[A. Banerjee]{Avas Banerjee}
\address[A. Banerjee]{Theoretical Statistics and Mathematics Unit, Indian Statistical Institute, Delhi Center, S.J. Sansanwal Marg, New Delhi, Delhi 110016, India.}
\email{avas24r@isid.ac.in}

\author[D. Ganguly]{Debdip Ganguly}
\address[D. Ganguly]{Theoretical Statistics and Mathematics Unit, Indian Statistical Institute, Delhi Center, S.J. Sansanwal Marg, New Delhi, Delhi 110016, India.}
\email{debdip@isid.ac.in}
    
\author[P. Roychowdhury]{Prasun Roychowdhury}
\address[P. Roychowdhury]{Department of Mathematics, Indian Institute of Technology Hyderabad, Kandi, Sangareddy, Telangana, 502285, India.} 
\email{prasunrc@math.iith.ac.in}


\date{\today}

\theoremstyle{plain}
\newtheorem{theorem}{Theorem}[section]
\newtheorem{proposition}{Proposition}[section]
\newtheorem{lemma}{Lemma}[section]

\newtheorem{remark}{Remark}[section]
\newtheorem{definition}{Definition}[section]

\numberwithin{equation}{section} \allowdisplaybreaks

\usepackage[text={6.8in,10in},centering]{geometry}
\newcommand{\hn}{\mathbb{H}^N}
\newcommand{\dv}{\: {\rm d}v_{\hn}}
\newcommand{\dvg}{\: {\rm d}v_{g}}
\newcommand{\gradg}{\nabla_g}
\newcommand{\gradhn}{\nabla_{\hn}}

\newcommand{\lapg}{\Delta_{g}}

\newcommand{\m}{{M_{\psi}}}
\newcommand{\dx}{\:{\rm d}x}
\newcommand{\dm}{\:{\rm d}m_g}
\newcommand{\dy}{\:{\rm d}y}
\newcommand{\dt}{\:{\rm d}t}

\newcommand{\dr}{\:{\rm d}r}
\newcommand{\dsn}{\:{\rm d}\theta}
\newcommand{\sn}{\mathbb{S}^{N-1}}
\newcommand{\rn}{\mathbb{R}^N}

\newcommand{\cm}{\mathcal{M}}
\newcommand{\dvgh}{\: {\rm d}v_{\mathbb{H}^N}}

\usepackage{thmtools}

\newtheorem{theorema}{Theorem}[section]

\begin{document}

\begin{abstract}
In continuation of our recent work on sharp quantitative Hardy inequalities on Cartan--Hadamard manifolds \cite{BGR26}, we establish quantitative stability for the Poincar\'e--Hardy inequality on Riemannian model manifolds. The prototypical case is the hyperbolic space $\mathbb{H}^N$, where the relevant quadratic form is that of the shifted Laplacian $-\Delta_{\mathbb{H}^N}-\frac{(N-1)^2}{4}$, and $\frac{(N-1)^2}{4}$ is the bottom of the $L^2$-spectrum of $-\Delta_{\mathbb{H}^N}$. We show that the Poincar\'e--Hardy deficit controls a suitably normalized distance, measured in the weak Lorentz space $L^{2^*,\infty}$, from the family of formal extremizers. We further extend these results to Cartan--Hadamard manifolds satisfying appropriate curvature assumptions. The approach of \cite{BGR26} does not carry over to this setting; our analysis requires a different strategy. The proof rests on a
change of function based on the conformal factor,  which turns the deficit exactly into the Euclidean Hardy deficit, and on a comparison of weak Lorentz norms on dyadic annuli. We also prove a rigidity theorem that characterizes Riemannian model manifolds through the qualitative stability of radialization in the Lorentz norm relative to the \it formal extremizers\rm. In addition, we show that a logarithmically weighted deficit controls the oscillation of functions between any two radii, while the unweighted deficit cannot give such control. For nonradial functions, the weighted deficit also controls the
angular deviation in a weighted $L^2$-norm. As an application, we derive a quantitative remainder term for the Poincar\'e inequality on $\mathbb{H}^N$ that accounts for both the deviation of spherical averages from the family of formal extremizers and the contribution of the nonradial component.
\end{abstract}

\maketitle

\section{Introduction}

Let $(\cm,g)$ be an $N$-dimensional Cartan--Hadamard manifold, that is, a complete, simply connected Riemannian manifold with everywhere non-positive sectional curvature. It is well known that if the sectional curvatures of $\cm$ are bounded above by a \emph{strictly negative} constant, then $\cm$ supports a Poincar\'e-type inequality (also called an $L^2$-gap inequality): there exists a constant $\lambda_1(\cm)>0$ such that
\begin{align}\label{poincare}
\int_{\cm} |\nabla_g u|^2 \, \mathrm{d}v_g \ge \lambda_1(\cm) \int_{\cm} u^2 \, \mathrm{d}v_g, \qquad \forall\, u \in C_c^\infty(\cm).
\end{align}
 
A substantial body of recent work has been devoted to improving \eqref{poincare} by means of optimal, or nearly optimal, Hardy weights, that is, by adding to the right-hand side a term of the form $\int_{\cm} W u^2 \, \mathrm{d}v_g$ with $W \ge 0$ as large as possible. A comprehensive account of Hardy weights for second-order elliptic operators can be found in \cite{pinch}. Poincar\'e--Hardy inequalities with sharp constants were first obtained in \cite{ak-13} and \cite{Gan-jfa}. The prototypical example of $\cm$ is the hyperbolic space $\mathbb{H}^N$, for which the bottom of the $L^2$-spectrum in \eqref{poincare} is $\lambda_1(\hn)=\left(\frac{N-1}{2}\right)^2$. In this setting, it was proved in \cite{Gan-jfa} that, for $N\ge 3$ and every $u\in C_c^\infty(\mathbb{H}^N\setminus\{x_0\})$,
\begin{align}\label{poin_hardy_sharp}
\int_{\mathbb{H}^N} |\nabla_{\mathbb{H}^N} u|^2 \, \mathrm{d}v_{\mathbb{H}^N} \ge \left( \frac{N-1}{2} \right)^{2} \int_{\mathbb{H}^N} u^2 \, \mathrm{d}v_{\mathbb{H}^N} + \frac{1}{4} \int_{\mathbb{H}^N} \frac{u^2}{r^2} \, \mathrm{d}v_{\mathbb{H}^N},
\end{align}
where $r:=\mathrm{dist}(x,x_0)$ denotes the geodesic distance from a fixed pole $x_0\in\mathbb{H}^N$. All constants in \eqref{poin_hardy_sharp} are sharp in a suitable sense.
 
Further improvements of \eqref{poin_hardy_sharp}, together with an analysis of the corresponding extremals, were obtained in \cite{BGGP}, where the Hardy-type weights are singular at a fixed point of $\hn$. In \cite{EGR}, inequality \eqref{poin_hardy_sharp} was studied and improved through the associated radial operator. Higher-order Poincar\'e inequalities and their improvements by $L^2$-type Hardy weights were investigated in \cite{EG, prc-20}. Improvements of Poincar\'e-type inequalities on curved spaces have also been pursued in several other directions. On the hyperbolic space, sharp constants and improved $L^p$-versions of the Poincar\'e inequality with Hardy-type remainder terms were studied in \cite{ngo, ELGG}, and improved Hardy inequalities on certain subspaces of the Sobolev space were obtained in \cite{prc-pams}. Hardy--Poincar\'e--Sobolev type inequalities on hyperbolic spaces and related Riemannian manifolds were established in \cite{flg}, and Lorentz-type refinements of sharp higher-order inequalities were obtained in \cite{ngn-1}. On Cartan--Hadamard manifolds, sharp spectral gap estimates for higher-order operators were derived in \cite{kris-1}. Interpolation between the Brezis--V\'azquez and Poincar\'e inequalities on non-negatively curved spaces was considered in \cite{KS}, and Poincar\'e--Hardy-type inequalities on manifolds and graphs were treated in \cite{fish}. Weighted Poincar\'e inequalities and their applications, for instance to the Poisson equation, have been studied in \cite{msu}. We refer to these works and the references therein for further results.
 
Inequality \eqref{poin_hardy_sharp} is known to hold on more general Riemannian manifolds. Since the statements of our main results depend on the underlying geometry, we first describe the class of manifolds under consideration.

\subsection{Geometric setting}

Let $(\cm,g)$ be an $N$-dimensional Riemannian manifold with a pole $x_0$, and let $r(x):=\mathrm{dist}(x,x_0)$ denote the Riemannian distance from the pole. We assume that the sectional curvature in the radial directions, denoted by $K_R$, satisfies
\begin{equation}\label{curv}
K_R(x) \le -\xi(r(x)) \le 0 \qquad \forall\, x \in \cm,
\end{equation}
for some non-negative function $\xi\in C([0,\infty))$. In particular, \eqref{curv} implies that $\cm$ is a Cartan--Hadamard manifold. Associated with $\xi$, we let $\psi:[0,\infty)\to[0,\infty)$ be the unique solution of the Cauchy problem
\begin{equation}\label{curvmod}
\begin{cases}
\psi''(r) - \xi(r)\psi(r) = 0, & r > 0, \\
\psi(0) = 0, \quad \psi'(0) = 1.
\end{cases}
\end{equation}
Since $\xi\ge 0$, the function $\psi$ is positive and convex on $(0,\infty)$, and the initial conditions yield $\psi(r)\ge r$ for all $r\ge 0$.

\medskip
 
An $N$-dimensional \emph{Riemannian model} $(M_\psi,g_\psi)$ is an $N$-dimensional Riemannian manifold with a pole $x_0\in M_\psi$ whose metric is given in spherical coordinates by
\begin{equation}\label{metric}
{\rm d}s^2 = {\rm d}r^2 + \psi^2(r)\, {\rm d}\theta^2,
\end{equation}
where ${\rm d}\theta^2$ is the standard metric on the unit sphere $\sn$ and $\psi$ satisfies
\begin{align}\label{psi}
\psi\in C^\infty([0,+\infty)), \quad \psi > 0 \text{ on } (0,+\infty), \quad \psi'(0) =1, \quad \psi^{(2k)}(0)= 0 \ \text{ for all } k\geq 0.
\end{align}
Here $r=\mathrm{dist}(x,x_0)$ is the geodesic distance from $x$ to the pole. Every point $x\in\m\setminus\{x_0\}$ can be written in polar coordinates $(r,\theta)\in(0,\infty)\times\sn$, where $\theta$ records the direction of the minimizing geodesic joining $x_0$ to $x$. The choices $\psi(r)=r$ and $\psi(r)=\sinh r$ give the Euclidean space $\mathbb{R}^N$ and the hyperbolic space $\hn$, respectively. Model manifolds form a special but important subclass of warped products; see \cite[Section~3.10]{G09} for general background and \cite[Section~1.8]{AMR16}.
 
The conditions in \eqref{psi} are necessary and sufficient for the smoothness of $\m$. In many analytical arguments only $\psi(0)=0$ and $\psi'(0)=1$ are used; without the full set of conditions in \eqref{psi}, however, the metric may fail to be regular at the pole. Since $\psi$ is prescribed on the whole half-line $[0,\infty)$, the model manifold is complete and noncompact, which is the setting of interest in this work. Throughout, $\psi$ satisfies
\begin{align}\label{convex-assump}
\psi''(r)\geq 0 \qquad \text{in } (0,+\infty),
\end{align}
which implies
\begin{align}\label{ins-assump}
\psi'(r)\geq 1 \qquad \text{in } (0,+\infty).
\end{align}
Combining \eqref{psi} and \eqref{convex-assump}, one readily obtains
\begin{align}\label{sturm}
\psi(r) \geq r \quad \text{and} \quad \frac{\psi'(r)}{\psi(r)} \geq \frac{1}{r} \qquad \text{for all } r \in (0,+\infty).
\end{align}

\subsection{The Poincar\'e--Hardy identity and the stability question}

We recall the Poincar\'e--Hardy identity on Riemannian model manifolds; see also \cite[Theorem~2.5]{Gan-jfa} and \cite[Theorem~2.1]{EGR}. Moreover, \cite[Theorem~1.1]{FLLM} established the following identity:
\begin{theorema}[Flynn, Lam, Lu and Mazumdar \cite{FLLM}]\label{recallph}
Let $N \geq 2$ and let $\m$ be an $N$-dimensional Riemannian model manifold such that $\psi$ satisfies \eqref{psi}-\eqref{convex-assump}. Then, for all $u \in C_c^{\infty}(\m \setminus \{x_0\})$,
\begin{multline}\label{ph_def}
\int_{\m} |\gradg u|^2 \dvg = \frac14 \int_{\m} \frac{u^2}{r^2} \dvg + \frac{N-1}{4} \int_{\m} \Lambda(r)\, u^2 \dvg \\
+ \frac{(N-3)(N-1)}{4} \int_{\m} \frac{u^2}{\psi^2(r)} \dvg + \int_{\m} \chi(r)^2 \left|\gradg\left(\frac{u}{\chi(r)}\right)\right|^2 \dvg,
\end{multline}
where $\Lambda(r)$ is the geometric term defined in \eqref{lambdarad} and $\chi(r)=r^{\frac{1}{2}}(\psi(r))^{-\frac{N-1}{2}}.$
\end{theorema}
 
Motivated by \eqref{ph_def}, for an $N$-dimensional Cartan--Hadamard model manifold $(\m,g_\psi)$ and $u\in C_c^\infty(\m\setminus\{x_0\})$, we define the \emph{Poincar\'e--Hardy deficit}
\begin{align}\label{deficit-model}
\mathcal{D}_{\m}(u) := \int_{\m} |\gradg u|^2 \dvg - \int_{\m} W(r)\, u^2 \dvg,
\end{align}
where
\begin{align*}
W(r) := \frac{1}{4r^2} + \frac{(N-1)(N-3)}{4\psi^2 (r)} + \frac{N-1}{4}\Lambda(r).
\end{align*}

\begin{remark}\label{rem-D12}
{\rm 
Let $\mathcal D^{1,2}(\m)$ denote the completion of $C_c^\infty(\m\setminus\{x_0\})$ with respect to $\|\nabla_g u\|_{L^2(\m)}$. Using density arguments and Fatou's lemma, all the stability estimates proved below for
$u\in C_c^\infty(\m\setminus\{x_0\})$ can be extended to all
$u\in\mathcal D^{1,2}(\m)$. For simplicity, we state and prove all
results for $u\in C_c^\infty(\m\setminus\{x_0\})$. }
\end{remark}

Identity \eqref{ph_def} also identifies the family of formal extremizers
\begin{align}\label{ext-prof}
\Phi_a(r):=a\, r^{\frac{1}{2}}(\psi(r))^{-\frac{N-1}{2}}, \qquad a\in \mathbb{R}.
\end{align}

\begin{remark}
{\rm
Heuristically, let $u_0\neq 0$, be a formal extremizer of \eqref{ph_def}, then
\begin{align*}
    \int_{\m} \chi(r)^2 \left|\gradg\left(\frac{u_0}{\chi(r)}\right)\right|^2 \dvg=0.
\end{align*}
Therefore, 
\begin{align*}
    \left|\gradg\left(\frac{u_0}{\chi(r)}\right)\right|^2=0 \qquad \text{ a.e.}
\end{align*}
Hence, $u_0$ is constant multiplication of $r^{\frac{1}{2}}(\psi(r))^{-\frac{N-1}{2}}$. This shows, at least heuristically, that the set $\{\Phi_a(r)\}_{a\in \mathbb{R}}$ is the space of all formal extremizers.
}
\end{remark}
These functions do not belong to the energy space, but they do belong to the weak Lorentz space $L^{\frac{2N}{N-2},\infty}(\m)$ (see Lemma~\ref{space-hp-ext}). It is therefore natural to ask whether the deficit controls the distance from $u$ to the family $\{\Phi_a\}$, that is, whether there exists a constant $C>0$, independent of $u\in C_c^\infty(\m\setminus\{x_0\})$, such that
\begin{align}\label{ques}
\mathcal{D}_{\m}(u) \ge C \, \mathrm{dist}(u, \{\Phi_a\}).
\end{align}
 
The aim of this paper is to study this question quantitatively on Cartan--Hadamard model manifolds. Sharp Poincar\'e--Hardy inequalities and the related identities on the hyperbolic space and on Riemannian model manifolds were established in \cite{Gan-jfa, BGGP, EGR, FLLM}; these results form the basic framework for the present work. Quantitative stability for Hardy-type inequalities has been investigated in several settings. In the Euclidean case, Cianchi and Ferone \cite{cf-aihp} proved a quantitative stability estimate for the Hardy inequality, and related results were subsequently obtained for Hardy inequalities on Cartan--Hadamard manifolds and for fractional Hardy inequalities in $\mathbb{R}^N$; see \cite{BGR26, BGS, RSY}. This leads to the question of whether the Poincar\'e--Hardy inequality admits an analogous estimate, namely whether the deficit controls the distance from the family of formal extremizers. Further natural questions concern the extension of such estimates to general Cartan--Hadamard manifolds, the rigidity of the underlying geometry, and the pointwise oscillation of functions with small deficit.
 
More generally, stability estimates for geometric and functional inequalities have received considerable attention in recent years. Contributions include results for the Caffarelli--Kohn--Nirenberg inequalities \cite{cfll}, the Hardy--Littlewood--Sobolev inequality \cite{Car17, lu-2, clt-aim-25, clt-maan-26, CLT-arxiv}, the Heisenberg--Pauli--Weyl uncertainty principle \cite{MV21, DN24, arxiv-hpw}, the Sobolev inequality \cite{be, f-duke, fn, cf-jems}, the isoperimetric inequality \cite{maggi-ann}, the Euclidean $L^p$-Poincar\'e inequality \cite{FT, IZ, YZ}, and the Heisenberg uncertainty principle on the hyperbolic space \cite{dgll}, among others.
 
In this paper we answer question \eqref{ques} in the affirmative. To the best of our knowledge, stability for the Poincar\'e--Hardy inequality has not been studied previously.

\subsection{Main results}

For $u\in C_c^\infty(\m\setminus\{x_0\})$, we introduce the normalized distance
\begin{align}\label{dist-def}
\mathrm{dist}_{\m}(u) := \inf_{a \in \mathbb{R}}
\frac{\| u - \Phi_a \|_{L^{2^*, \infty}(\m)}}
{\left\| u(\cdot) \left( \frac{\psi(r)}{r} \right)^{\frac{N-1}{2}} \right\|_{L^{2^*, 2}(\m, \dm)}},
\end{align}
where $2^* \coloneqq \frac{2N}{N-2}$, the measure $\dm$ is given by
\[
\dm = \left(\frac{r}{\psi(r)} \right)^{N-1} \dvg,
\]
and the Lorentz spaces are defined in \eqref{org-quasinorm}.
 
Our first result concerns radial functions on model manifolds.
 
\begin{theorem}\label{stab-rad-hp-main}
Let $(M_\psi, g_\psi)$ be an $N$-dimensional Riemannian model with $N \geq 3$, and fix pole $x_0 \in \m$. There exists a dimensional constant $C > 0$ such that, for every radial function $u \in C_c^\infty(\m \setminus \{x_0\})$,
\begin{equation}\label{eq:stab-rad-hp-main}
\mathcal{D}_{\m}(u) \ge C \left( \int_{\m} \frac{u^2}{r^2} \, \mathrm{d}v_g \right) \big(\mathrm{dist}_{\m}(u)\big)^4.
\end{equation}
\end{theorem}

\begin{remark}\label{rem:stab-rad}
{\rm

\smallskip
\noindent The distance $\mathrm{dist}_{\m}(u)$ is invariant under $u\mapsto \lambda u$ for $\lambda\neq0$, while both $\mathcal{D}_{\m}(u)$ and $\int_{\m}u^2r^{-2}\,\mathrm{d}v_g$ are homogeneous of degree two. Hence \eqref{eq:stab-rad-hp-main} is invariant under scalar multiplication, and it can be equivalently written as
$$
\frac{\mathcal{D}_{\m}(u)}{\displaystyle\int_{\m}\frac{u^2}{r^2}\,\mathrm{d}v_g}\;\ge\; C\,\big(\mathrm{dist}_{\m}(u)\big)^4 .
$$
Thus, for radial functions, a small deficit relative to the Hardy term forces $u$ to be close, in the normalized weak Lorentz sense, to the family of formal extremizers $\{\Phi_a\}$.

}
\end{remark}

Now we extend the above result to functions not necessarily radial. To this end, let $u \in C_c^{\infty}(\m\setminus{ \{ x_0 \}})$,  and define its \textit{spherical average} by
\begin{align}\label{rad}
\bar{u}(r):=\frac{1}{|\sn|}\int_{\sn}u(r,\theta)\;\dsn, \qquad r>0.
\end{align}

For general functions, the deficit controls both the distance of the spherical average $\bar{u}$ (see \eqref{rad}) from the family $\{\Phi_a\}$ and the angular component $u-\bar u$. In particular, if the deficit is small, then $\bar{u}$ is close to $\Phi_a$ for some $a\in\mathbb{R}$, and on compact subsets $u$ itself is close to the extremizers in the Marcinkiewicz norm.

\begin{theorem}\label{stab-nrad-hp-main}
Let $(M_\psi, g_\psi)$ be an $N$-dimensional Riemannian model with $N \geq 3$, and fix pole $x_0 \in \m$. Then
\begin{equation}\label{eq:stab-nrad-hp-main}
\mathcal{D}_{\m}(u) \geq C \left( \int_{\m} \frac{\bar{u}^2}{r^2} \dvg \right) \big(\mathrm{dist}_{\m}(\bar{u})\big)^4
+ (N-1) \int_{\m} \frac{(u - \bar{u})^2}{\psi(r)^2} \dvg
\end{equation}
for all $u \in C_{c}^\infty(\m \setminus \{x_0\})$, where $C > 0$ depends only on $N$ and $\m$, and $\bar{u}$ is given by \eqref{rad}.
\end{theorem}

\begin{remark}\label{rem:stab-nrad}
{\rm
The right-hand side of \eqref{eq:stab-nrad-hp-main} consists of two terms of a different nature. The first term measures the distance of the spherical average $\bar u$ from the family of formal extremizers $\{\Phi_a\}$. The second term controls the nonradial component $u-\bar u$. For radial $u$ we have $u=\bar u$, so the second term vanishes and \eqref{eq:stab-nrad-hp-main} reduces to Theorem~\ref{stab-rad-hp-main}.

The constant $N-1$ in front of the angular term is the first nonzero eigenvalue of $-\Delta_{\sn}$. It arises from the splitting of the deficit into its radial and angular parts, combined with the Poincar\'e inequality on $\sn$.

Since $\psi(r)\ge r$, the weight $\psi(r)^{-2}$ is bounded above by $r^{-2}$, and it decays at infinity; on $\mathbb{H}^N$ it decays exponentially. Hence the deficit controls the nonradial component only in the weighted space $L^2\big(\m,\psi^{-2}\,\dvg\big)$. This control is strong near the pole and on bounded sets, but weak at infinity.
}
\end{remark}

We next consider general Cartan--Hadamard manifolds satisfying \eqref{curv}. We recall the Poincar\'e--Hardy inequality of \cite[Theorem~4.1]{BGGP}. 
 
\begin{theorema}[Berchio, Ganguly, Grillo and Pinchover \cite{BGGP}]\label{hp-cartan}
Let $N\geq 3$ and let $\cm$ be an $N$-dimensional Cartan--Hadamard manifold satisfying \eqref{curv}, with $\psi$ defined by \eqref{curvmod}. Then, for all $u \in C_c^{\infty}(\cm\setminus\{x_0\})$,
\begin{multline}\label{eq:hp-cartan}
\int_{\cm}|\nabla_{\cm} u|^2\dvg
-\frac{N-1}{4}\int_{\cm}
\left[
2\frac{\psi''}{\psi}
+(N-3)\frac{\psi'^2-1}{\psi^2}
\right]u^2\dvg
\\ \geq
\frac14\int_{\cm}\frac{u^2}{r^2}\dvg
+\frac{(N-1)(N-3)}{4}\int_{\cm}\frac{u^2}{\psi^2}\dvg.
\end{multline}
\end{theorema}
 
For the Poincaré--Hardy inequality \eqref{eq:hp-cartan} on a Cartan--Hadamard manifold $\cm$ with a  function $\psi$ as in Theorem~\ref{hp-cartan}, we introduce the associated energy deficit functional $\mathcal{D}_{\cm}^\psi \colon C_c^\infty(\cm\setminus\{x_0\}) \to \mathbb{R}$ defined by
\begin{equation}\label{eq:deficit-def}
    \mathcal{D}_{\cm}^\psi(u) := \int_{\cm} |\nabla_{\cm} u|^2 \dvg - \int_{\cm} V_{\psi}(r) u^2 \dvg,
\end{equation}
where the potential $V_{\psi}$ is given by
\begin{equation}\label{eq:potential-def}
    V_{\psi}(r) := \frac{N-1}{4} \left[ 2\frac{\psi''}{\psi} + (N-3)\frac{(\psi')^2 - 1}{\psi^2} \right] + \frac{1}{4r^2} + \frac{(N-1)(N-3)}{4\psi^2}.
\end{equation}

In contrast with the model case, $\mathcal{D}_{\cm}^\psi$ is not given by an exact identity, and the reduction to the Euclidean Hardy deficit is not available on $\cm$. We therefore compare $u$ with the model $M_\psi$ through its \emph{radialization}
\begin{equation}\label{l2sph}
\tilde{u}(r):=\left(\frac{1}{|\sn|}\int_{\mathbb S^{N-1}}|u(r,\theta)|^{2}\dsn\right)^{1/2},
\qquad r>0,
\end{equation}
regarded as a radial function on $M_\psi$. Note that $\tilde{u}=|u|$ if $u$ is
radial, and that $\tilde{u}$ differs from the spherical average $\bar u$ in
\eqref{rad}. Under \eqref{curv}, the deficit on $\cm$ dominates the deficit on
$M_\psi$ of $\tilde{u}$ (see Proposition~\ref{propcomp}), which allows us to
transfer the radial stability estimate to $\cm$.

 \begin{theorem}\label{thm:main-cartan-hadamard}
Let $(\cm, g)$ be an $N$-dimensional Cartan--Hadamard manifold with $N \ge 3$ satisfying \eqref{curv}, and let $\psi$ be as in Theorem~\ref{hp-cartan}. Then there exists a constant $C > 0$ such that, for every $u \in C_c^\infty(\cm \setminus \{x_0\})$,
\begin{equation}\label{eq:main-cartan-hadamard}
\mathcal{D}_{\cm}^\psi(u) \ge C \left( \int_{\m} \frac{\tilde{u}^2}{r^2} \, {\rm d}v_{g_\psi} \right) \big(\mathrm{dist}_{\m}(\tilde{u})\big)^4,
\end{equation}
where $(\m, g_\psi)$ is the associated model manifold and $\tilde{u}$ is defined by \eqref{l2sph}.
\end{theorem}
 
It is natural to ask whether a stability property of this type constrains the geometry. More precisely, if closeness of the radialization to the extremal profile controls closeness of the function itself through a general modulus, must $\cm$ be isometric to $\m$? The next result shows that this is the case.
 
\begin{theorem}\label{th:rigidity}
Let $(\cm, g)$ be a Cartan--Hadamard manifold and let $\m$ be the associated model manifold such that \eqref{curv} is satisfied. Suppose that there exists a function $\omega:[0,\infty)\to[0,\infty)$, right-continuous at $0$ with $\omega(0)=0$, such that, for every $u\in L^{2^*,\infty}(\cm)$ and every $t \ge 0$,
$$
\bigl\|\tilde{u}-\Phi\bigr\|_{L^{2^*,\infty}(\m)} \leq t
\quad\Longrightarrow\quad
\bigl\|u-\Phi\bigr\|_{L^{2^*,\infty}(\cm)} \leq \omega(t),
$$
where $\tilde{u}$ denotes the radialization of $u$ and $\Phi(r)=r^{\frac{1}{2}}(\psi(r))^{-\frac{N-1}{2}}$ is the extremal profile. Then $\cm$ is isometric to $\m$.
\end{theorem}
 
Finally, we study the pointwise oscillation of functions on model manifolds. The oscillation of $u/\Phi$ between two arbitrary radii is controlled by the square root of a weighted deficit.  Let $a>1$. For $u\in C_c^\infty(\m\setminus\{x_0\})$, the \emph{weighted Poincar\'e--Hardy deficit} is
\begin{equation}\label{intro_weight-defi-hp}
\mathcal{D}_{\m}^{w_a}(u)
:= \int_{\m}
\frac{r\,(1+|\ln r|)^a}{(\psi(r))^{N-1}} \left| \gradg\left(\frac{(\psi(r))^{\frac{N-1}{2}}\, u }{r^{\frac{1}{2}}}\right)\right|^2 \dvg .
\end{equation}
 
\begin{theorem}\label{wg-stab-rad-hp}
Let $(\m,g_{\psi})$ be an $N$-dimensional Riemannian model with $N\geq 2$, and fix $a>1$. Let $u \in C_{c,\mathrm{rad}}^\infty(\m\setminus\{x_0\})$ and set
$$
h(x)=h(r) := \frac{u(r)}{\Phi(r)}, \qquad x=(r,\theta)\in \m\setminus\{x_0\},
$$
where $\Phi(r)=r^{\frac{1}{2}}(\psi(r))^{-\frac{N-1}{2}}$. Then, for all $r_1, r_2 \in (0,\infty)$,
\begin{align}\label{hp-stab-prep}
|h(r_1)-h(r_2)| \leq C \left(\mathcal{D}_{\m}^{w_a}(u) \right)^{1/2},
\end{align}
where $\mathcal{D}_{\m}^{w_a}(u)$ is defined in \eqref{intro_weight-defi-hp}, $C=\omega_N^{-1/2}\sqrt{\tfrac{2}{a-1}}$, and $\omega_N$ is the surface measure of $\sn$.
\end{theorem}

\subsection{Strategy of the proofs}

The main tools are a conformal transformation on Riemannian model manifolds, the decomposition of a function into its radial and nonradial parts, comparison arguments on Cartan--Hadamard manifolds, and a weighted Cauchy--Schwarz inequality for the oscillation estimates.
 
\begin{itemize}
\item \emph{Radial functions on model manifolds (Theorem~\ref{stab-rad-hp-main}).} We reduce the problem to the Euclidean Hardy inequality via the conformal factor
$$
J(r):=\left(\frac{r}{\psi(r)}\right)^{\frac{N-1}{2}}
$$
and the transformation $v=u/J$. The resulting identity gives an exact correspondence between the Poincar\'e--Hardy deficit on $M_\psi$ and the Euclidean Hardy deficit of $v$, to which the known Euclidean stability estimate applies. To return to $M_\psi$, we compare the Lorentz norms of the transformed and original functions; the comparison of the weak Lorentz norms is obtained by decomposing the domain into annuli according to the size of $J$.
 
\item \emph{Nonradial functions on model manifolds (Theorem~\ref{stab-nrad-hp-main}).} We write $u$ as the sum of its spherical average and an angular component, and the deficit splits accordingly into radial and nonradial contributions. The radial estimate is applied to the spherical average. The angular component is controlled through the spherical harmonic decomposition, using the fact that the first nonzero eigenvalue of $-\Delta_{\mathbb S^{N-1}}$ equals $N-1$.
 
\item \emph{Cartan--Hadamard manifolds (Theorem~\ref{thm:main-cartan-hadamard}).} The key step is a ground-state transformation
$$
\Gamma_\psi(r):=r^{1/2}(\psi(r))^{-\frac{N-1}{2}}.
$$
The curvature comparison yields a lower bound for the associated quadratic form in terms of the squared gradient of the transformed function. Combining this with a comparison between the volume density of $\cm$ and that of the model manifold, and passing to the radialized function by the Cauchy--Schwarz inequality, we reduce the problem to the estimate already established on $M_\psi$.
 
\item \emph{Rigidity (Theorem~\ref{th:rigidity}).} We argue by contradiction. If $\cm$ is not isometric to $M_\psi$, then its volume density strictly exceeds the model density on some open region. We construct test functions $u_k(r,\theta)=\Phi(r)g_k(\theta)$, where the angular functions $g_k$ are supported in this region, normalized in $L^2(\mathbb S^{N-1})$, and concentrate on sets of vanishing measure. Their weak Lorentz norms diverge, while their radializations coincide with the prescribed radial profile in the sense used in the argument. The assumed stability property would force the sequence to remain bounded in the weak Lorentz norm, which is a contradiction.
 
\item \emph{Pointwise oscillation (Theorem~\ref{wg-stab-rad-hp}).} For radial $u$, we estimate the difference of $u/\Phi$ at two arbitrary radii using the fundamental theorem of calculus and the Cauchy--Schwarz inequality with the logarithmic weight $r(1+|\ln r|)^a$. The key observation is that
$$
\int_0^\infty \frac{\dr}{r(1+|\ln r|)^a} = \frac{2}{a-1}<\infty, \qquad a>1.
$$
The Poincar\'e inequality on $\mathbb S^{N-1}$ then extends the oscillation estimate to nonradial functions. We also show, by means of a suitable sequence of radial test functions, that the unweighted Poincar\'e--Hardy deficit does not yield a uniform pointwise oscillation estimate of this type, which explains the role of the logarithmic weight.
\end{itemize}

The paper is organized as follows. Section~\ref{prelim} contains the geometric and functional-analytic preliminaries, including the curvature comparison estimates and the spherical harmonic decomposition. Also, in this section, we establish the required properties of the associated weak Lorentz space. Section~\ref{stab-hp-model} is devoted to the quantitative stability estimates on Riemannian model manifolds. In Section~\ref{stab-hp-cartan}, we extend the stability result to general Cartan--Hadamard manifolds and establish the rigidity theorem. In Section~\ref{stab-hp-osc}, we study the pointwise oscillation of radial and nonradial functions and show that the original deficit does not provide the same uniform oscillation control. Finally, in the Appendix (Section~\ref{app:alt-proofs}), we present alternative proofs of the Poincar\'e--Hardy inequality using symmetrization and a vector field method.

\section{Preliminaries: Geometric and functional analytic framework}\label{prelim}


\subsection{Curvature and Laplace-Beltrami Operator}
It is well known that there exists an orthonormal frame $\{F_{j} \}_{j = 1, \ldots, N}$ on $(\m,g,\psi)$ where $F_{N}$ corresponds to the radial coordinate, and $F_{1}, \ldots, F_{N-1}$ to the spherical coordinates, for which $F_{i} \wedge F_{j}$ makes the operator $\mathcal{R}$ diagonalizable as follows:
$$
\mathcal{R} (F_{i} \wedge F_{N}) = - \frac{\psi^{\prime \prime}}{\psi} F_{i} \wedge F_{N}, \quad i < N,
$$
$$
\mathcal{R} (F_{i} \wedge F_{j}) = - \frac{(\psi^{\prime})^2 - 1}{\psi^2} F_{i} \wedge F_{j}, \quad i,j < N.
$$
	
The eigenvalues of the operator $\mathcal{R}$,
\begin{equation}\label{curvature}
K(r) = - \frac{\psi^{\prime \prime}(r)}{\psi(r)}\quad \text{and}  \quad H(r) = - \frac{(\psi^{\prime}(r))^2 - 1}{\psi^{2}(r)},
\end{equation}
are called the sectional curvatures w.r.t. planes containing the radial direction and, respectively, orthogonal to it. Finally, a further crucial quantity in our statements will be
	\begin{equation}\label{lambdarad}
		\Lambda_{\psi}(r) := \Lambda(r) = - 2 K(r) - (N-3) H(r)\,,
	\end{equation}
where $\Lambda(r)$ is related to the spectrum of the Laplacian; in particular, when $\psi(r)=\sinh(r)$, then $\Lambda(r)=N-1$,  and  $\frac{(N-1)}{4} \Lambda(r)$ coincides with the bottom of the spectrum of the Laplacian in $\hn$.


In terms of the local coordinate system $\{x^i\}_{i=1}^{N},$ one can write
\begin{align*}
g=\sum g_{ij}{\rm d}x^i\dx^j.
\end{align*}
The Laplace-Beltrami operator $\lapg$ with respect to the metric $g$ is defined as follows
\begin{align*}
\lapg:=\sum \frac{1}{\sqrt{\text{det }(g_{ij})}}\frac{\partial}{\partial x^i}\bigg(\sqrt{\text{det }g_{ij}}\:g^{ij}\frac{\partial}{\partial x^j}\bigg),
\end{align*}
where $(g^{ij})=(g_{ij})^{-1}$. Also, we denote $\gradg$ as the Riemannian gradient, and for functions $u$ and $v$, we have\begin{align*}
\langle \gradg u , \gradg v \rangle_g= \sum g^{ij}\frac{\partial u}{\partial x^i}\frac{\partial v}{\partial x^j}.
\end{align*}
For simplicity, we shall use the notation $|\gradg u| = \sqrt{g(\gradg u,\gradg u)}$. Due to our geometry function $\psi$, we can write these operators more explicitly. Namely, for $x\in\m$, in terms of the polar coordinate, we can write $x=(r, \theta)=(r, \theta_{1},\ldots, \theta_{N-1})\in(0,\infty)\times\sn$ and the Riemannian Laplacian of a scalar function $u$ on $\m$ is given by 
\begin{equation*}
	\Delta_{g_\psi} u (r, \theta)  =
	\frac{1}{(\psi(r))^{N-1}} \frac{\partial}{\partial r} \left[ (\psi (r))^{N-1} \frac{\partial u}{\partial r}(r, \theta) \right] \\
	+ \frac{1}{(\psi(r))^2 } \Delta_{\mathbb{S}^{N-1}} u(r, \theta),
\end{equation*}
where $\Delta_{\mathbb{S}^{N-1}}$ is the Riemannian Laplacian on the unit sphere $\mathbb{S}^{N-1}$. Also, let us recall that the gradient in terms of the polar coordinate decomposition is given by
\begin{equation*}
	\nabla_{g_{\psi}} u(r, \theta)=\bigg(\frac{\partial u}{\partial r}(r, \theta), \frac{1}{\psi(r)}\nabla_{\sn}u(r, \theta)\bigg),
\end{equation*}
where $\nabla_{\sn}$ denotes the gradient on the unit sphere $\sn$.
	
For any $\delta>0$, we denote by $B_\delta(x_0):=\{x\in \m\,:\, \text{dist}(x,x_0)<\delta \}$ the geodesic ball in $\m$ with center at a fixed pole $x_0$ and radius $\delta$. For any function $u\in L^1(\m)$, the \textit{polar coordinate} decomposition can be written as follows
\begin{align*}
\int_{\m}u(x)\dvg=\int_{\sn}\int_{0}^{\infty}u(r,\theta)\:(\psi(r))^{N-1}\dr\dsn,
\end{align*}
where $\dsn$ denotes the measure on the unit sphere.

\subsection{Polar-Coordinates}

Fix $x_0 \in \cm$. Since the exponential map is a local diffeomorphism near $0 \in T_{x_0}\cm$, writing $v = r\theta$ with $r > 0$ and $\theta \in S_{x_0}\cm \, (\mbox{the unit sphere in $T_{x_0}\cm$}) \simeq \mathbb{S}^{N-1}$ defines geodesic polar coordinates by $x = \text{Exp}_{x_0}(r\theta).$ 
In general, these coordinates are defined only up to the cut locus of $x_0$. However, if $\cm$ is a Cartan-Hadamard manifold, $\text{Exp}_{x_0}$ is a global diffeomorphism, so they are globally defined on $\cm \setminus \{x_0\}$. In these coordinates,
\begin{align*}
g = {\rm d}r^2 + g_{r} = {\rm d}r^2 + g_{ij}(r,\theta)\, {\rm d}\theta^i {\rm d}\theta^j.
\end{align*}
and the Laplace-Beltrami operator decomposes into radial and spherical components:
\begin{align*}
\Delta_g = \frac{\partial^2}{\partial r^2} + m(r,\theta)\frac{\partial}{\partial r} + \Delta_{\partial B_r(x_0)},
\end{align*}
where $\Delta_{\partial B_r(x_0)}$ is the Laplacian on the geodesic sphere $\partial B_r(x_0)$, and $m(r,\theta) = \frac{\partial}{\partial r} \left( \ln \sqrt{\vert{}g\vert{}} \right)$ represents the mean curvature of $\partial B_r(x_0)$ in the radial direction. We recall a result from \cite{GW, G}.

\begin{lemma}\cite{GW, G}\label{vol bound}
Let $\cm$ be an $N (\geq 2)$ dimensional Cartan-Hadamard manifold such that the curvature condition \eqref{curv} holds.  Let $\psi$ be defined in \eqref{curvmod}. Then 
$$m(r,\theta)\geq(N-1)\frac{\psi'(r)}{\psi(r)} \quad\forall\, r>0,\, \theta\in\mathbb{S}^{N-1}.$$
\end{lemma}


\subsection{Symmetrization}
Let us denote the volume of a geodesic ball $B_r(x_0)$ centered at the pole $x_0$ and with radius $r>0$ by the following identity,
\begin{align}\label{vol}
    V(r):=V(B_r(x_0))=\omega_N\int_0^r (\psi(t))^{N-1}\dt,
\end{align}
where $\omega_N$ denotes the  total area of the $(N-1)$-dimensional unit sphere $\sn$. We note that $V'(r)=\omega_N(\psi(r))^{N-1}$, and using \eqref{psi}, we can say that $V'(r)>0$ for all $r\in(0,\infty) $. Therefore, $V$ is strictly increasing. Moreover, it is a smooth and invertible function. Let us denote the inverse of $V$ by $G:(0,\infty)\to (0,\infty)$ that is 
\begin{align}\label{inv-vol}
    G(s):=V^{-1}(s) \qquad \text{ for all } s>0.
\end{align}

We continue by recalling the notion of rearrangements on a manifold $\m$ and the basic measure-theoretic facts that underlie symmetrization. For a measurable function $u:\m\to\mathbb{R}$, its distribution function
$\mu_u:[0,\infty)\to[0,\infty]$ is defined by
$$
\mu_u(t):=\big|\{x\in\m:\ |u(x)|>t\}\big|,
$$
where $|A|:=\mathrm{Vol}_g(A)$ denotes the Riemannian volume of a measurable set $A\subset\m$. Let $u^\star$ be the standard one-dimensional decreasing \emph{Hardy-Littlewood} rearrangement in $\m$, which is defined by 
\begin{align}\label{star}
   u^\star(s)= \inf\{t>0: |\{x\in \m: |u(x)|>t\}|\leq s\} \quad \text{ for all } s\geq 0.
\end{align}

Then we can define the \emph{Schwarz rearrangement} of $u$ as the radial function $u^\sharp$ defined for every $x\in \m$ by
\begin{align}\label{sharp}
    u^\sharp(x):=u^\star(V(r)),
\end{align}
where $r=\text{dist}(x,x_0)$.

\subsection{Spherical Harmonics}
We recall the spherical harmonic decomposition in the $L^2(\m)$ framework (see \cite[Lemma~2.1]{MSS15}), which will serve as a fundamental tool in the proofs of our main results. Let $u(x)=u(r,\theta)\in C_{c}^\infty(\m)$, $r\in({0},+\infty)$ and $\theta\in \sn$, we can write
\begin{equation*}
		u(x):=u(r,\theta)=\sum_{n=0}^{\infty}a_n(r)P_n(\theta)
\end{equation*}
in $L^2(\m)$, where $\{ P_n \}$ is an orthonormal system of spherical harmonics and 
\begin{equation}\label{def-an}
		a_n(r)=\int_{\sn}u(r,\theta)P_n(\theta) \dsn.
\end{equation} 
A spherical harmonic $P_n$ of order $n$ is the restriction to $\sn$ of a homogeneous harmonic polynomial of degree $n$. Moreover, it satisfies $$-\Delta_{\sn}P_n=\lambda_n P_n$$ for all $n\in\mathbb{N}\cup\{0\}$, where $\lambda_n=n^2+(N-2)n$ are the eigenvalues of Laplace Beltrami operator $-\Delta_{\sn}$ on $\sn$ with corresponding geometric multiplicity $c_n$. We note that $\lambda_n\geq N-1$ for $n\geq 1$, $\lambda_0=0$, $c_0=1$, $c_1=N$ and for $n\geq 2$ 
\begin{equation*}
c_n=\binom{N+n-1}{n}-\binom{N+n-3}{n-2}.
\end{equation*}


\subsection{Comparison Geometry}
We say a Riemannian manifold $(\cm,g)$ is a Cartan--Hadamard manifold if it is complete, simply connected, and admits non-positive sectional curvature, i.e., the sectional curvature $\text{K}_{\cm}\leq 0$ along each plane section at each point of $\cm$. Let us fix a point $x_0\in \cm$ called the pole or the origin of the manifold $\cm$. Let $r(x)=\text{dist}(x, x_0)$ be the geodesic distance between $x\in \cm$ and $x_0$. Note that, $r(x)$ is smooth on $\cm\setminus\{ x_0\}$ and for all $x\in \cm\setminus\{x_0\}$ satisfies $|\nabla_g r(x)|_g=1$. For the Cartan--Hadamard manifold $(\cm,g)$, the exponential map $\text{Exp}_{x_0}\::\: \text{T}_{x_0}\cm\rightarrow \cm$ is a diffeomorphism, where $\text{T}_{x_0}\cm$ is the tangent space to $\cm$ at the pole $x_0$. 

For any function $f\in C^1(\cm)$, we define the radial derivation $\partial_r=\frac{\partial}{\partial r}$ along the geodesic curve starting from pole $x_0$ by 
\begin{align*}
\partial_r f(x) = \frac{{\rm d}(f\circ \text{Exp}_{x_0})}{{\rm d}r}\big(\text{Exp}_{x_0}^{-1}(x)\big),
\end{align*}
where $\frac{{\rm d}}{{\rm d}r}$ denotes the radial derivation on $T_{x_0}\cm$, i.e., denoting $F=f\circ \text{Exp}_{x_0}$, we have
\begin{align*}
\frac{{\rm d}}{{\rm d}r}F(\sigma)=\bigg\langle \frac{\sigma}{|\sigma|}\:,\:\nabla F(\sigma)\bigg\rangle, \quad \quad \sigma\in T_{x_0}(\cm)\setminus\{0\}.
\end{align*}

For any $\delta>0$, we denote by $B_\delta(x_0):=\{x\in \cm\,:\, \text{dist}(x,x_0)<\delta \}$ the geodesic ball in $\cm$ with center at fixed pole $x_0$ and radius $\delta$. For any function $f\in L^1(\cm)$, the polar coordinate decomposition can be written as follows
\begin{align*}	\int_{\cm}f(x)\dvg=\int_{\sn}\int_{0}^{\infty}f(\text{Exp}_{x_0}(r\theta))\:\eta(r,\theta)r^{N-1}\dr\dsn,
\end{align*}
where $\dsn$ denotes the measure on the unit sphere of the tangent space $\text{T}_{x_0}\cm$ and $\eta(r,\theta)$  is the density function for the manifold $(\cm,g)$. For details, we refer to \cite{rim-2,rim-1}. Thus, we have the expression of the Jacobian term in the form 
\begin{align*}
\lambda(r,\theta)=\eta(r,\theta)\:r^{N-1}.
\end{align*}
Also, see \cite[p.~166-169]{rim-2}, it is known that $\eta(r,\theta)$ is increasing and there holds
\begin{align}\label{imp-den}
\eta(r,\theta)=1+O(r^2) \text{ for } r\rightarrow 0^+.
\end{align}

Let us consider Cartan--Hadamard manifolds that admit constant curvature, i.e., $\text{K}_{\cm} \equiv -b$ for some $b\geq 0$. Then it is clear that $\eta(r,\theta)=\eta^b(r)$, where 
\begin{equation}
\eta^b(r)=\;
\begin{dcases}
		1 & \text{ if } b=0, \\
		\bigg(\frac{\sinh (\sqrt{b}r)}{\sqrt{b}r}\bigg)^{N-1}  & \text{ if } b>0. \\
	\end{dcases}
\end{equation}

Now, let us focus on the Cartan--Hadamard manifolds whose sectional curvature is  $K_{\cm}\leq -b$ for some $b\geq 0$.  First, for $b\geq 0$, we consider the function $C^b :(0,\infty)\rightarrow \mathbb{R}$ defined by
\begin{equation*}
	C^b(r)=\;
	\begin{dcases}
		\frac{1}{r} & \text{ if } b=0, \\
		\sqrt{b} \coth (\sqrt{b} r)  & \text{ if } b>0, \\
	\end{dcases}
\end{equation*}
and the function $D^b :[0,\infty)\rightarrow \mathbb{R}$ defined by
\begin{equation*}
	D^b(r)=\;
	\begin{dcases}
		0 & \text{ if } b=0, \\
		r\, C^b(r)-1  & \text{ if } b>0. \\
	\end{dcases}
\end{equation*}
Then, the Bishop--G\"unther comparison theorem  \cite[p.~172]{rim-2} says that
\begin{align}\label{density_comp}
 (\ln \eta(r,\theta))_r=\frac{\eta_r(r,\theta)}{\eta(r,\theta)}\geq \frac{\eta^b_r(r)}{\eta^b(r)}   = \frac{N-1}{r} D^b(r)\qquad \text{ for } r>0.
\end{align}
$D^b(r)$ is a nonnegative function and therefore for any Cartan--Hadamard manifolds, we have 
\begin{align}\label{den-der}
\frac{\eta_r(r,\theta)}{\eta(r,\theta)}\geq 0.
\end{align}


\subsection{Marcinkiewicz Space and Formal extremizer}
This subsection is devoted to establishing the framework for the quantitative forms of the Poincar\'e--Hardy inequalities. Since the formal extremizer does not belong to the natural energy space, we next identify the appropriate weak functional setting in which it can be accommodated. In particular, we introduce the relevant Lorentz space and show that the formal extremizer belongs to this weak space.

Let $(\m,g_{\psi},\psi)$ be a Cartan--Hadamard model manifold with dimension $N\geq 3$. We aim to do stability analysis in the Marcinkiewicz space, which is the ambient space containing all the formal extremizers. In this regard, we now recall the standard Lorentz quasinorm. For $p \in (1,\infty)$ and 
$q \in [1,\infty]$, the \textit{Lorentz quasinorm} is defined by
\begin{equation}\label{org-quasinorm}
  \|u\|_{L^{p,q}(\m)}=
\begin{cases}
   \left(\displaystyle\int_0^{\infty}\!\!\left(s^{\frac{1}{p}}\, 
   u^\star(s)\right)^{q}\frac{\mathrm{d}s}{s}\right)^{\frac{1}{q}},
   & \text{if } q<\infty,\\[1.2em]
   \displaystyle\sup_{s>0}\, s^{\frac{1}{p}}u^\star(s),
   & \text{if } q=\infty,
\end{cases}
\end{equation}
where $u^\star$ is the standard one-dimensional decreasing \emph{Hardy-Littlewood} rearrangement in $\m$ (see \eqref{star}). From now on we will always denote
\begin{align*}
    \Phi_a(r):=a r^{\frac{1}{2}}(\psi(r))^{-\frac{N-1}{2}} \quad\text{ for any }a\in \mathbb{R}\setminus\{0\}. 
\end{align*}

Now we are interested in seeing the underlying space for our formal extremizer $\{\Phi_a\}$. 

\begin{lemma}\label{space-hp-ext}
 Let $(\m,g_{\psi},\psi)$ be an $N$-dimensional Cartan–Hadamard model manifold with $N\geq 3$. Then the family $\{\Phi_a\}$ belongs to the weak Lorentz space $L^{\frac{2N}{N-2},\infty}(\m)$ defined in \eqref{org-quasinorm}.
\end{lemma}
\begin{proof}
Consider first $a> 0$. The derivative of $\Phi_a$ is
$$
\Phi_a'(r) = a \, r^{1/2} (\psi(r))^{-\frac{N-1}{2}-1} \left[ \frac{\psi(r)}{2 r} - \frac{N-1}{2} \psi'(r) \right].
$$

By using \eqref{sturm}, it follows that $\Phi_a'(r) \le 0$ for $r>0$. Therefore, $\Phi_a$ is radial and decreasing for all $r>0$. Since $\Phi_a$ is radial and decreasing, its decreasing rearrangement satisfies
$$
\Phi_a^\star(s) = \Phi_{|a|}(r), \quad \text{ with } r = G(s),
$$
where $G$ is defined in \eqref{inv-vol} inverse of the volume function $V$ defined in \eqref{vol}. The case $a<0$ follows similarly, since the Lorentz norm depends on $|\Phi_a|$ , and we can write the weak Lorentz quasi-norm as
$$
\|\Phi_a\|_{L^{\frac{2N}{N-2},\infty}(\m)} = \sup_{s>0} s^{(N-2)/(2N)} \Phi_a^\star(s) =\sup_{r>0} V(r)^{(N-2)/(2N)} \Phi_a^\star(V(r)) = \sup_{r>0} V(r)^{(N-2)/(2N)} \Phi_{|a|}(r).
$$

We observe that 
\begin{align}\label{psi=r}
    \lim_{r\to 0^+}\frac{\psi(r)}{r}=1,
\end{align}
and so we can write $\psi(r)=r+o(r)$ for $r\to 0^+$. Using this, we can deduce $V(r)=\frac{\omega_{N}}{N}r^N+o(r^N)$ for $r\to 0^+$. Therefore, using these estimates, we deduce 
\begin{align*}
V(r)^{(N-2)/(2N)} \Phi_{|a|}(r)=|a|\left(\frac{\omega_N}{N}\right)^{\frac{N-2}{2N}}+o(1)=O(1) \qquad \text{ for } r\to 0^+.
\end{align*}
 
Now we have to estimate for large $r$. So, using \eqref{ins-assump} and from the definition of $V$ we have
\begin{align*}
    V(r)=\omega_N\int_0^r(\psi(t))^{N-1}\dt\leq \omega_N (\psi(r))^{N-1}\,r \quad \text{ for } r>0.
\end{align*}
Hence, for any $r>0$, we have 
\begin{align*}
    V(r)^{(N-2)/(2N)} \Phi_{|a|}(r)\leq |a| \, \omega_N^{\frac{(N-2)}{2N}} (\psi(r))^{\frac{(N-1)(N-2)}{2N}} r^{\frac{(N-2)}{2N}} r^{\frac{1}{2}} (\psi(r))^{-\frac{N-1}{2}}.
\end{align*}
Now, by using \eqref{sturm}, we complete
\begin{align*}
   V(r)^{(N-2)/(2N)} \Phi_{|a|}(r)=   O(1) \quad \text{ for } r\to \infty.
\end{align*}
Therefore, combining these estimates, the supremum is finite, and hence $\Phi_a \in L^{\frac{2N}{N-2},\infty}(\m)$.
\end{proof}

\section{Quantitative Poincar\'e-Hardy inequality: Proof of Theorems~\ref{stab-rad-hp-main}, \ref{stab-nrad-hp-main}}\label{stab-hp-model}

We shall now develop several auxiliary estimates that will be used in the quantitative analysis. These preliminary results provide the key ingredients for controlling the distance from the formal extremizer and for relating the deficit in the Poincaré--Hardy inequality to a suitable stability quantity. Finally, we combine these stepping-stone lemmas to establish the main quantitative Poincaré--Hardy inequality on model manifolds.

 In particular, in the Euclidean case ($\psi(r)=r$), \eqref{deficit-model} reduces to the well-known Hardy deficit, and  is denoted by
 \begin{align*}
     \mathcal{D}_{\rn}(u) = \int_{\rn} \vert{}\nabla_{\rn} u\vert{}^2 \dx - \frac{(N-2)^2}{4}\int_{\rn} \frac{ u^2}{|x|^2} \dx.
 \end{align*}

We define the following  \it conformal transformation \rm function
 \begin{align}\label{conf-vol}
     J(r):=\left( \frac{r}{\psi (r)} \right)^{\frac{N-1}{2}} \qquad \text{ for all } r>0.
 \end{align}

\subsection{Auxiliary Results}
In the following lemma, we consider a conformal transformation from $u \in C_{c, \text{rad}}^{\infty}(\m\setminus\{x_0\})$ to $v \in C_{c, \text{rad}}^{\infty}(\rn\setminus\{0\}),$ where $C_{c, \text{rad}}^{\infty}(.)$ denotes the space of compactly supported smooth radial functions, and we show that the Poincar\'e-Hardy deficit corresponding to $u$ is equal to the Hardy deficit corresponding to $v$.
\begin{lemma}\label{def-comp}
  Let $u \in C_{c, rad}^\infty(\m \setminus \{ x_0 \})$. Define $v: \rn \setminus \{0\} \to \mathbb{R}$ by
  \begin{align*}
      v(x) := \frac{u(r)}{J(r)},
  \end{align*}
  where $r = \vert{}x\vert{}$. Then $\mathcal{D}_{\m}(u) = \mathcal{D}_{\rn}(v)$.
\end{lemma}
\begin{proof}
    First, we note that
    \begin{align*}
        \vert{}\gradg u\vert{}^2 = v^2 \vert{}\gradg J\vert{}^2 + J^2 \vert{}\gradg v\vert{}^2 + \frac{1}{2} \left\langle \gradg(J^2), \gradg(v^2)\right\rangle_g.
    \end{align*}
    Substituting this into $\mathcal{D}_{\m}(u)$ and using the volume element transformation $\dvg=J(r)^{-2}\dx$, we deduce
    \begin{align*}
        \mathcal{D}_{\m}(u) = \int_{\rn} J^{-2} \left[ J^2 \vert{}\nabla_{\m} v\vert{}^2 + \left( \vert{}\nabla_{\m} J\vert{}^2 - \frac{1}{2}\Delta_{\m}(J^2) - W(r)J^2 \right) v^2 \right] \dx.
    \end{align*}

    Computing the action of the Laplacian on the radial weight $J(r)$ leads to ``\textit{magical identity}"
    \begin{align*}
        \vert{}\nabla_{\m} J\vert{}^2 - \frac{1}{2}\Delta_{\m}(J^2) - W(r)J^2 = - \frac{(N-2)^2}{4r^2} J^2,
    \end{align*}
    in which the various potential terms condense into a single Hardy-type term.

    Finally, since $u$ is radial, thereby $v$ is as well. This gives $\vert{}\nabla_{\m} v\vert{}^2 = (\partial_r v)^2 = \vert{}\nabla_{\rn} v\vert{}^2$. Hence, $ \mathcal{D}_{\m}(u)$ exactly coincides with $ \mathcal{D}_{\rn}(v)$.
\end{proof}

\begin{remark} 
{\rm 
For the hyperbolic space $\mathbb{H}^N,$ the above change of function defines a unitary operator

$$
  u \longmapsto \left(\frac{\sinh r}{r}\right)^{\frac{N-1}{2}} u
$$
 from $L^{2}\big((0,\infty),\, \sinh^{N-1} r \, dr\big)$ onto $L^{2}\big((0,\infty),\, r^{N-1} \, dr\big)$. In other words, it identifies radial $L^2$ functions on $\mathbb{H}^N$ with radial $L^2$ functions on $\mathbb{R}^N$. This transformation was previously used to study the nonlinear Schr\"odinger equation on $\mathbb{H}^N$ by Christianson and Marzuola~\cite{CM10} and by Banica and Duyckaerts~\cite{BD15}.  Moreover, such a change of function has previously been employed in the study of Poincar\'e-Hardy and very recently of Poincar\'e-Sobolev inequalities \cite{Gan-jfa},  and \cite{DGLL} respectively. 
 }
\end{remark}

\begin{remark}\label{rem}
{\rm 
The change of variables used above is a geometric feature which we record
for clarity. Identify $\m\setminus\{x_0\}$ and
$\rn\setminus\{0\}$ through their common polar coordinates $(r,\theta)$,
and let $\Phi$ denote this identification. If $u$ is radial and
$$
 u=J\, \widetilde v,\qquad \widetilde v:=v\circ\Phi,
$$
then both $\widetilde v$ on $\m$ and $v$ on $\rn$ are radial.
Consequently, the angular components of their gradients vanish and
$$
    |\nabla_{\m}\widetilde v|^2
    =|\partial_r\widetilde v|^2
    =|\partial_r v|^2
    =|\nabla_{\rn}v|^2.
$$
Thus, although $\Phi$ is not an isometry, the Euclidean and manifold gradient
norms coincide on radial functions. Moreover, since
$$
    \dvg=(\psi(r))^{N-1}\dr\dsn,
    \qquad
    dx=r^{N-1}\dr\,\dsn,
$$
and
$$
    J(r)^2=\left(\frac{r}{\psi( r)}\right)^{N-1},
$$
we have the exact measure identity $J^2\dvg=\dx$. Hence, for radial $u=J\, \widetilde v$, the conjugation by $J$ simultaneously
compensates for the change of volume element and identifies the corresponding
radial Dirichlet energies:
$$
    \int_{\m}J^2
    |\nabla_{\m}\widetilde v|^2\dvg
    =
    \int_{\rn}|\nabla_{\rn}v|^2\dx.
$$
This radial compatibility is the mechanism behind the Euclidean form of the
transformed functional.
}
\end{remark}

We first recall the following stability result for the Hardy inequality in the Euclidean setting, originally established by Cianchi and Ferone \cite[Theorem~1.1]{cf-aihp}. More recently, in \cite[Theorem~1.3]{BGS}, the stability estimate was obtained by an entirely different approach, leading to an improved stability exponent. We state below the Euclidean stability result in its improved form.

 \begin{theorem}[\cite{BGS}]\label{cf}
     Let $N \ge 3$. There exists a universal constant $C_E > 0$, depending only on $N$, such that for all $v \in \dot{H}^1(\rn)$, there holds
     $$\mathcal{D}_{\rn}(v) \ge C_E\left(\int_{\rn}\frac{v^2}{r^2}\dx\right) \left(\inf_{a \in \mathbb{R}}\frac{ \Vert{}v - v_a\Vert{}_{L^{2^*, \infty}(\rn)}}{\|v\|_{L^{2^*, 2}(\rn)}}\right)^4,$$
     where $v_a(x) = a \vert{}x\vert{}^{-\frac{N-2}{2}}$ are the formal extremizers of the Euclidean Hardy inequality. 
      \end{theorem}

 In fact, the above infimum is attained. 
  \begin{lemma}\label{lem-main}
     Let $N \ge 3$ and $v\in C_{c,rad}^\infty(\rn\setminus\{0\})$. Then there exists $a_0\in \mathbb{R}$ such that
     $$\mathcal{D}_{\rn}(v) \ge C_E\left(\int_{\rn}\frac{v^2}{r^2}\dx\right) \left(\dfrac{ \Vert{}v - v_{a_0}\Vert{}_{L^{2^*, \infty}(\rn)}}{\|v\|_{L^{2^*, 2}(\rn)}}\right)^4,$$
     where $v_{a_0}(x) = a_0 \vert{}x\vert{}^{-\frac{N-2}{2}}$ and $C_E$ is the same constant as in Theorem~\ref{cf}.
 \end{lemma}
\begin{proof}
Put $w(x)=|x|^{-\frac{N-2}{2}}\in L^{2^*,\infty}(\rn)$ and define
$F(a)=\|v-aw\|_{L^{2^*,\infty}(\rn)}$ for $a\in\mathbb R$.

For measurable $f,g$ and $s_1,s_2>0$ one has
$(f+g)^\star(s_1+s_2)\le f^\star(s_1)+g^\star(s_2)$. Taking
$s_1=(1-\varepsilon)s$, $s_2=\varepsilon s$ with $\varepsilon\in(0,1)$ and
multiplying by $s^{1/p}$ gives
\begin{equation}\label{eq:qtri}
\|f+g\|_{L^{p,\infty}}\le(1-\varepsilon)^{-1/p}\|f\|_{L^{p,\infty}}
+\varepsilon^{-1/p}\|g\|_{L^{p,\infty}} .
\end{equation}

Now, we will show that $F$ is continuous. To this end, apply \eqref{eq:qtri} with $f=v-bw$, $g=(b-a)w$, and we have
$$
F(a)\le(1-\varepsilon)^{-1/p}F(b)+\varepsilon^{-1/p}|a-b|\,\|w\|_{L^{p,\infty}} .
$$
Fix $\varepsilon$ and let $a\to b$ to get
$\limsup_{a\to b}F(a)\le(1-\varepsilon)^{-1/p}F(b)$; then let
$\varepsilon\to0$ to obtain $\limsup_{a\to b}F(a)\le F(b)$. Exchanging the
roles of $a$ and $b$ gives $\liminf_{a\to b}F(a)\ge F(b)$. Hence $F$ is
continuous.

Next, we turn to show that $F$ is coercive.  Since $aw=v-(v-aw)$, \eqref{eq:qtri} with $\varepsilon=\tfrac12$ gives
$|a|\,\|w\|_{L^{p,\infty}}\le 2^{1/p}\big(\|v\|_{L^{p,\infty}}+F(a)\big)$, i.e.
$$
F(a)\ \ge\ 2^{-1/p}|a|\,\|w\|_{L^{p,\infty}}-\|v\|_{L^{p,\infty}},
$$
and hence $F(a)\to\infty$ as $|a|\to\infty$.

Finally, a continuous coercive function on $\mathbb R$ attains its minimum, so there
is $a_0\in\mathbb R$ with
$$
\|v-v_{a_0}\|_{L^{2^*,\infty}(\rn)}=F(a_0)=\inf_{a\in\mathbb R}\|v-v_a\|_{L^{2^*,\infty}(\rn)} .
$$
Inserting this in Theorem~\ref{cf}, where the infimum over $a$ appears, yields
$$
\mathcal D_{\rn}(v)\ge C_E\Big(\int_{\rn}\frac{v^2}{r^2}\,\dx\Big)
\Big(\frac{\|v-v_{a_0}\|_{L^{2^*,\infty}(\rn)}}{\|v\|_{L^{2^*,2}(\rn)}}\Big)^4 ,
$$
with the same constant $C_E$.
\end{proof}

 Now we trace back all the expressions from the transformed function $v$ to the original function $u$ in the following series of lemmas. The first lemma gives that the Euclidean Hardy potential term is identically equal to the Hardy potential in the manifold. This is stated below:
 
\begin{lemma}\label{lem-hardy-wg-com}
Let $u$ and $v$ be smooth, compactly supported functions related as in Lemma~\ref{def-comp}. Then
\begin{align*}
\int_{\mathbb{R}^N}\frac{v^2}{|x|^2}\, \dx
=
\int_{M_{\psi}}\frac{u^2}{r^2}\, \dvg.
\end{align*}
\end{lemma}

\begin{proof}
Writing the integral on $\mathbb{R}^N$ in polar coordinates and using the relation

$$
v(r,\theta)=J(r)^{-1}u(r, \theta), \quad r >0,
$$

we obtain
\begin{align*}
\int_{\mathbb{R}^N}\frac{v^2}{|x|^2}\dx
&=
\int_{\mathbb{S}^{N-1}}\int_0^\infty
\frac{J(r)^{-2}u^2(r,\theta)}{r^2}\,
r^{N-1}\dr\dsn.
\end{align*}
Since, by definition,
$$
J^2(r)=\frac{r^{N-1}}{\psi^{N-1}(r)},
$$
it follows that
$$
J(r)^{-2}r^{N-1}
=
\psi^{N-1}(r).
$$

Consequently,
\begin{align*}
\int_{\mathbb{R}^N}\frac{v^2}{|x|^2}\, \dx
&=
\int_{\mathbb{S}^{N-1}}\int_0^\infty
\frac{u^2(r,\theta)}{r^2}\,
\psi^{N-1}(r)\dr\,\dsn\
=
\int_{M_{\psi}}\frac{u^2}{r^2}\,\dvg,
\end{align*}
where we have used

$$
\dvg=\psi^{N-1}(r)\dr\,\dsn.
$$

This proves the claim.
\end{proof}

 \medskip

Next, we establish a key proposition relating the Lorentz norms of $u$ and $v$ under the conformal transformation. In particular, for radial functions, we show that the corresponding distribution functions and level sets of $u$ and $v$ can be suitably compared. This comparison will allow us to transfer the relevant Lorentz-space estimates between the Euclidean and model-manifold settings.

\begin{proposition}\label{lem-sup-level-comp}
    Let $N \geq 3,$ and let $u$ and $v$ be smooth, compactly supported radial functions related as in Lemma~\ref{def-comp}. Then
     \begin{equation}\label{complicated expression}
         \Vert{}v\Vert{}_{L^{2^*, 2}(\rn)} = \left( 2^* \int_0^\infty t \left[ \int_{\mathcal{A}_t(u)} J(r)^2 \dvg \right]^{\frac{N-2}{N}} \dt \right)^{\frac{1}{2}}=\left\Vert u(\cdot) J(r)^{-1} \right\Vert_{L^{2^*, 2}(\m, \dm)},
     \end{equation}
    where the super-level set $\mathcal{A}_t(u)$ is defined as
    \begin{align*}
        \mathcal{A}_t(u) := \left\{ x \in \m : \vert{}u(x)\vert{} > t J(r) \right\},
    \end{align*}
    and the weighted measure $\dm$ is defined as
    \begin{align}\label{dmg}
        \dm =J(r)^2 \dvg.
    \end{align}   
\end{proposition}

\begin{proof}
By the equivalent definition of $L^{2^*, 2}(\rn)$ (refer \cite[Proposition~1.4.9]{grafa}), we have
\begin{align}\label{dist-ex-1}
    \Vert{}v\Vert{}_{L^{2^*, 2}(\rn)}^2 = 2^* \int_0^\infty t \left[ \mu_{\rn}\left(\{ x \in \rn : \vert{}v(x)\vert{} > t \}\right) \right]^{\frac{N-2}{N}}\dt.
\end{align}
Now, since $u$ and $v$ are radial functions through an identification (see Remark~\ref{rem}), we have 
\begin{align*}
    \{ x \in \rn : \vert{}v(x)\vert{} > t \}= \{ x \in \m : \vert{}u(x)\vert{} > t J(r) \}=\mathcal{A}_t(u).
\end{align*}
Hence,
\begin{align*}
    \mu_{\rn}\left(\{ x \in \rn : \vert{}v(x)\vert{} > t \}\right) = \int_{\mathcal{A}_t(u)} \dx = \int_{\mathcal{A}_t(u)} J(r)^2 \dvg.
\end{align*}
Now, substituting this into \eqref{dist-ex-1}, we have
\begin{align}\label{dist-ex-2}
     \Vert{}v\Vert{}_{L^{2^*, 2}(\rn)}^2 = 2^* \int_0^\infty t \left(\int_{\mathcal{A}_t(u)} J(r)^2 \dvg\right)^{\frac{N-2}{N}}\dt.
\end{align}
Now, let us define a scaled function $f: \m\setminus\{x_0\} \to \mathbb{R}$ by
\begin{align*}
    f(x) := u(x) J(r)^{-1}.
\end{align*}
Then
\begin{align*}
    \mathcal{A}_t(u)=\{ x \in \m : \vert{}f(x)\vert{} > t \}.
\end{align*}
Moreover, substituting the above in \eqref{dist-ex-2}, we have
\begin{align*}
     \Vert{}v\Vert{}_{L^{2^*, 2}(\rn)}^2 &= 2^* \int_0^\infty t \left(\int_{\mathcal{A}_t(u)} \dm\right)^{\frac{N-2}{N}}\dt\\
     &=2^* \int_0^\infty t\,  \left[m_g(\{ x \in \m : \vert{}f(x)\vert{} > t \})\right]^{\frac{N-2}{N}}\dt=\left\Vert u(\cdot) J(r)^{-1} \right\Vert_{L^{2^*, 2}(\m, \dm)}^2.
\end{align*}
\end{proof}

To transfer the stability estimate from \(\mathbb{R}^N\) back to the model manifold $\m$, we need to establish a comparison between the corresponding Marcinkiewicz norms. More precisely, we shall show that, under the conformal transformation, the Marcinkiewicz norm of a function on the manifold is bounded above by the corresponding Euclidean Marcinkiewicz norm.

To prove this comparison, we employ a dyadic decomposition of the level sets. This decomposition enables us to estimate the distribution functions of the transformed functions on successive level intervals and, consequently, to control their Lorentz norms uniformly. The resulting estimate will be a key ingredient in transferring the quantitative stability estimate from the Euclidean setting to the model-manifold setting.
\medskip

\begin{proposition}\label{lem-unf-m-bound}
   Let $N \geq 3.$ For any measurable function $v: \rn\setminus\{0\} \to \mathbb{R}$, define $u: \m \setminus\{x_0\}\to \mathbb{R}$ by $u(x) = J(\vert{}x\vert{}) v(x)$. Then there exists a dimensional constant $C_{N} > 0$ such that
   \begin{align*}
       \Vert{}u\Vert{}_{L^{2^*, \infty}(\m)} \le C_N \Vert{}v\Vert{}_{L^{2^*, \infty}(\rn)}.
   \end{align*}
\end{proposition}
\begin{proof}
     Fix $\lambda > 0$ and consider the super-level set $E_\lambda := \{ x \in \m : \vert{}u(x)\vert{} > \lambda \}$. Now, a change of volume element gives
     \begin{align*}
         \mu_{\m}(E_\lambda) = \int_{E_\lambda} J(r)^{-2} \dx.
     \end{align*}
     Because of $\psi(r)\geq r$, we have $J(r)\in (0,1]$ for $r>0$. Hence, we partition $\rn \setminus \{0\}$ into dyadic annuli dictated by the conformal factor
     \begin{align*}
         A_k = \{ x \in \rn : 2^{-(k+1)} < J(\vert{}x\vert{}) \le 2^{-k} \} \quad \text{for all } k \in \mathbb{N} \cup \{0\}.
     \end{align*}
     Then for any $x \in E_\lambda \cap A_k$, we have $\vert{}u(x)\vert{} = J(\vert{}x\vert{}) \vert{}v(x)\vert{} > \lambda$. Since $J(\vert{}x\vert{}) \le 2^{-k}$ on $A_k$, this implies
     \begin{align*}
         \vert{}v(x)\vert{} > \frac{\lambda}{J(\vert{}x\vert{})} \ge \lambda \, 2^k.
     \end{align*}
     Thus $E_\lambda \cap A_k \subseteq B_k$, where
     \begin{align*}
         B_k:=\{ x \in \rn : \vert{}v(x)\vert{} > \lambda\, 2^k \}.
     \end{align*}
     On the annulus $A_k$, the volume weight satisfies $J(\vert{}x\vert{})^{-2} < (2^{-(k+1)})^{-2} = 4 \cdot 4^k$. Summing over all annuli gives
\begin{align*}
    \mu_{\m}(E_\lambda) = \sum_{k=0}^\infty \int_{E_\lambda \cap A_k} J(\vert{}x\vert{})^{-2} \dx \le \sum_{k=0}^\infty 4 \cdot 4^k \mu_{\rn}(B_k).
\end{align*}
Let us denote $M = \Vert{}v\Vert{}_{L^{2^*, \infty}(\rn)}$. By the definition of the Euclidean weak norm, we have 
\begin{align*}
    \mu_{\rn}(B_k) \le \frac{M^{2^*}}{(\lambda \, 2^k)^{2^*}}.
\end{align*}
Substituting this into the sum
\begin{align*}
    \mu_{\m}(E_\lambda) \le \frac{4 M^{2^*}}{\lambda^{2^*}} \sum_{k=0}^\infty 2^{(2 - 2^*)k}.
\end{align*}
 Since $2^*$ is a critical exponent,  it follows that $2 - 2^*$ is strictly negative, and the series converges to a purely dimensional constant $S_N$, where
\begin{align*}
   S_N= (1 - 2^{-\frac{4}{N-2}})^{-1}.
\end{align*}
Finally, we obtain
\begin{align*}
    \lambda^{2^*} \mu_{\m}(E_\lambda) \le 4 S_N M^{2^*}.
\end{align*}
Taking the supremum over all $\lambda > 0$ and raising to the power $1/2^*$ yields the desired bound with $C_N = (4 S_N)^{\frac{1}{2^*}}$.
\end{proof}

{\bf Proof of Theorem~\ref{stab-rad-hp-main}.}
  For  $u \in C_{c, rad}^\infty(\m \setminus \{ x_0 \})$, define $v \in C_{c, rad}^\infty(\rn\setminus\{0\})$ by
  \begin{align*}
     v(x) := J(\vert{}x\vert{})^{-1} u(x). 
  \end{align*}
  Now, by Lemma~\ref{def-comp}, Lemma~\ref{lem-main}, Lemma~\ref{lem-hardy-wg-com}, and  Proposition~\ref{lem-sup-level-comp}, there exists  $a\in \mathbb{R}$ such that
  \begin{align*}
      \mathcal{D}_{\m}(u)=\mathcal{D}_{\rn}(v) \ge C_E\left(\int_{\m} \frac{u^2}{r^2} \dvg\right) \left( \frac{ \Vert{}v - v_a\Vert{}_{L^{2^*, \infty}(\rn)}}{\left\Vert u(\cdot) \left( \frac{\psi(r)}{r} \right)^{\frac{N-1}{2}} \right\Vert_{L^{2^*, 2}(\m, \dm)}}\right)^4,
  \end{align*}
  where $v_a(x) = a \vert{}x\vert{}^{\frac{2-N}{2}}$ are the Euclidean Hardy extremizers. Now, observe that
  \begin{align*}
      u(x) - \Phi_a(x) = J(\vert{}x\vert{}) \left( v(x) - v_a(x) \right),
  \end{align*}
  and then applying Proposition~\ref{lem-unf-m-bound}, with $f_1 = u - \Phi_a$ and $f_2 = v - v_a$, we obtain
\begin{align*}
      \Vert{}v - v_a\Vert{}_{L^{2^*, \infty}(\rn)}^{4} \ge \frac{1}{C_N^{4}} \Vert{}u - \Phi_a\Vert{}_{L^{2^*, \infty}(\m)}^{4}\ge \frac{1}{C_N^{4}} \inf_{a\in\mathbb{R}}\Vert{}u - \Phi_a\Vert{}_{L^{2^*, \infty}(\m)}^{4}.
  \end{align*}
 Finally, using this in the above, we complete the proof. Moreover, the optimal dimensional constant is bounded below by $C = C_E / C_N^{4}$.
\hfill $\Box$

Next, we aim to extend Theorem~\ref{stab-rad-hp-main} to nonradial functions, which will subsequently yield the main theorem of the article. To this end, we first recall some notation and auxiliary results.

\medskip 
Recall  $\bar{u}$ denotes the spherical average of $u,$ then the corresponding angular component is defined by
\begin{align}\label{ang}
\bar{w}(x):=u(x)-\bar{u}(r).
\end{align}

The following lemma is immediate, and we omit the proof.

\begin{lemma}\label{lem-imdt}
Let \(u \in C_c^{\infty}(\m\setminus\{x_0\})\). Then:
\begin{itemize}
\item[(i)] \(\bar{u}\in C_{c,\mathrm{rad}}^{\infty}(\m\setminus\{x_0\})\) and \(\bar{w}\in C_c^{\infty}(\m\setminus\{x_0\})\);
\item[(ii)] for every \(r>0\),
\(        \int_{\sn} \bar{w}(r,\theta)\,\dsn=0.
   \)
\end{itemize}
\end{lemma}

We are now ready to decompose the Poincaré-Hardy deficit into its radial and angular components, as defined above.
\begin{lemma}\label{ortho-lem}
Suppose  $u \in C_c^{\infty}(\m\setminus\{x_0\})$ and $\bar{u}$ and $\bar{w}$ are defined as \eqref{rad} and \eqref{ang}  respectively. Then 
\begin{align*}
    \mathcal{D}_{\m}(u)=\mathcal{D}_{\m}(\bar{u})+\mathcal{D}_{\m}(\bar{w}).
\end{align*}
\end{lemma}
\begin{proof}
We have $\displaystyle \partial_r u= \bar{u}'(r)+\partial_r \bar{w}(r, \theta)$. Then, squaring  and using 
\begin{align*}
    \int_{\sn}\partial_r\bar{w}(r, \theta)\dsn=\partial_r\int_{\sn}\bar{w}(r, \theta)\dsn=0,
\end{align*}
we deduce
\begin{align*}
    \int_{\sn}(\partial_ru)^2\dsn=|\sn|\bar{u}'(r)^2+\int_{\sn}(\partial_r\bar{w})^2\dsn.
\end{align*}
Since $\bar u$ is radial, $\nabla_{\sn}u=\nabla_{\sn}\bar w$, so the angular part of the gradient is unchanged, i.e.,
$$
\int_{\sn}|\nabla_{\sn}u|^2\dsn=\int_{\sn}|\nabla_{\sn}\bar w|^2\dsn.
$$
Then multiplying by $(\psi(r))^{N-1}$ and doing integration w.r.t $r$, we deduce
\begin{align*}
    \int_{\m}|\gradg u|^2 \dvg=\int_{\m}|\gradg \bar{u}|^2 \dvg+\int_{\m}|\gradg \bar{w}|^2 \dvg.
\end{align*}
Moreover,  since $\displaystyle \int_{\sn}\bar{u}(r)\bar{w}(r, \theta)\dsn=0$ we have
$$\int_{\sn}u^2\dsn=|\sn|\bar{u}(r)^2+\int_{\sn}(\bar{w})^2\dsn.$$
Multiplying by $W(r)(\psi(r))^{N-1}$ and integrating in $r$ gives $$\int_{\m}Wu^2\dvg=\int_{\m}W\bar{u}^2\dvg+\int_{\m}W{\bar{w}}^2\dvg.$$
Subtracting the two identities proves the claim.
\end{proof}

\medskip

\begin{lemma}\label{lem-sph}
Let $v\in C_c^\infty(\m\setminus{\{ x_0 \}})$ have zero spherical mean, namely,

$$
\int_{\sn} v(r,\theta)\dsn=0
\qquad\text{for every }r>0.
$$

Then $v$ admits the spherical harmonic expansion

$$
v(r,\theta)=\sum_{n=1}^{\infty} a_n(r)P_n(\theta),
$$

where the sum starts from $n=1$ due to the vanishing spherical mean. Moreover,

$$
\mathcal{D}_{\m}(a_n(r))\geq 0
\qquad\text{for every }n\geq1.
$$

\end{lemma}

\begin{proof}
Expanding $v$ in terms of spherical harmonics
\begin{align*}
    v(x)=v(r,\theta)=\sum_{n=0}^{\infty}a_n(r)P_n(\theta).
\end{align*}
Using the definition of $a_0$ from  \eqref{def-an} and the zero spherical mean of $v$, we deduce $a_0(r)=0$.  Moreover, by exploiting the Poincar\'e-Hardy identity applied to radial functions $a_n(r)$, we reach the conclusion. 
\end{proof}

\begin{lemma}\label{ang-u}
Let $v \in C_c^{\infty}(\m\setminus\{x_0\})$ with zero spherical mean. Then there holds 
\begin{align*}
    \mathcal{D}_{\m}(v) \geq (N-1)\int_{\m}\frac{v^2}{( \psi(r))^2}\dvg.
\end{align*}
\end{lemma}

\begin{proof}
 Writing $v$ in terms of spherical harmonics and using Lemma~\ref{lem-sph}, we have 
 \begin{align*}
    v(x)=v(r,\theta)=\sum_{n=1}^{\infty}a_n(r)P_n(\theta).
\end{align*}
Then, using the orthonormal decomposition, we have
\begin{align*}
    \mathcal{D}_{\m}(v)&=\omega_N\sum_{n \ge 1} \int_0^{\infty} \left[(a_n')^2+\frac{\lambda_n}{\psi( r)^2}a_n^2-W(r)a_n^2\right]\psi^{N-1} \dr\\&=\sum_{n \ge 1}\left[\mathcal{D}_{\m}(a_n)+\lambda_n\omega_N\int_0^{\infty}\frac{a_n^2}{\psi ^2 }\psi ^{N-1} \dr\right]\\&\geq (N-1)\int_{\m}\frac{v^2}{( \psi(r))^2}\dvg,
\end{align*}
which follows using $\mathcal{D}_{\m}(a_n)\ge 0$ and $\lambda_n\ge (N-1)$ for all $n\geq 1$.
\end{proof}
%


{\bf Proof of Theorem~\ref{stab-nrad-hp-main}.}
We proceed in three steps:
First, we apply Lemma~\ref{ortho-lem} to separate the radial and nonradial terms. Next, applying Theorem~\ref{stab-rad-hp-main} to the spherical average $\bar{u}$ provides the lower bound for the radial part. Finally, combining this with the estimate for the remaining angular modes from Lemma~\ref{ang-u} completes the proof. \hfill $\Box$

\medskip


\section{Stability and Rigidity: Proof of Theorems~\ref{thm:main-cartan-hadamard}, \ref{th:rigidity}}\label{stab-hp-cartan}

Having established the stability of the Poincaré-Hardy inequality on Riemannian model manifolds in the previous section, we now extend our analysis to the setting of general Cartan--Hadamard manifolds with curvature assumptions. Recall that a positive supersolution to the linear Euler--Lagrange equation associated with \eqref{eq:hp-cartan} is provided by
\begin{equation}\label{eq:supersol-def}
    \Gamma_\psi(r) := r^{\frac{1}{2}} \psi(r)^{-\frac{N-1}{2}}.
\end{equation}


\medskip 

Next, we record several key properties of the supersolution $\Gamma_\psi$ and the geometry of $\cm$ that will play a central role in our analysis. For complete proofs, we refer the reader to \cite[Section~4]{Gan-jfa} and \cite[Section~8]{BGGP}:

\begin{lemma}\label{lem:gamma-properties}
Let $N \geq 3$, let $(\cm, g)$ be a Cartan--Hadamard manifold, and let $\psi$ be as in Theorem~\ref{hp-cartan}. Then the following assertions hold:
\begin{enumerate}
    \item $-\frac{\Delta_{\m} \Gamma_\psi}{\Gamma_\psi} = V_{\psi}$;
    \item $-\frac{\Delta_{\cm} \Gamma_\psi}{\Gamma_\psi} \ge V_{\psi}$ on $\cm$;
    \item the function $\Gamma_\psi$ is strictly monotonically decreasing;
    \item the volume density function satisfies $\eta(r, \theta) r^{N-1}\ge \psi^{N-1}(r)$ for all $r > 0$ and $\theta \in \mathbb{S}^{N-1}$.
\end{enumerate}
\end{lemma}

Finally, we apply the radialization technique and, using the Cauchy-Schwarz inequality and our already established stability result for radial functions, we present our final result.
\begin{proposition}\label{propcomp}
 Let $N\geq 3$ and $(\cm,g)$ be a Cartan-Hadamard manifold and $\psi$ be as in Theorem~\ref{hp-cartan}.  Also assume $(\m, g_\psi)$ is the corresponding Riemannian model manifold. Then for $u\in C_c^\infty(\cm\setminus\{x_0\})$, there holds
 \begin{align*}
     \mathcal{D}_{\cm}^\psi(u)\ge \mathcal{D}_\m(\tilde{u}),
 \end{align*}
 where radialization $\tilde{u}$ is defined in \eqref{l2sph}.
\end{proposition}

\begin{proof}
 First, consider the transformation $w:=\frac{u}{\Gamma_\psi}$. Then we have
 \begin{align*}
     \mathcal{D}_{\cm}^\psi(u)\geq \int_{\cm} \vert{}\nabla_{\cm} u\vert{}^2 \dvg + \int_\cm \left( \frac{\Delta_{\cm} \, \Gamma_\psi}{\Gamma_\psi}\right) u^2 \dvg = \int_\cm \Gamma_\psi^2 \vert{}\nabla_\cm w\vert{}^2 \dvg.
 \end{align*}
 Then, using polar coordinates and volume comparison, we deduce
\begin{align*}
       \mathcal{D}_{\cm}^\psi(u)\geq  \int_\cm \Gamma_\psi^2 \vert{}\nabla_\cm w\vert{}^2 \dvg\ & \ge \int_0^\infty \int_{\sn} w_r^2(r, \theta) \Gamma_\psi^2(r) \eta(r, \theta) r^{N-1}\dsn \dr \\ 
       &\ge \int_0^\infty \int_{\sn} w_r^2(r, \theta) \Gamma_\psi^2(r) \psi^{N-1}(r) \dsn \dr.
 \end{align*}
 
 Further, we define $z:=\frac{\tilde{u}}{\Gamma_\psi}$ and we observe
 \begin{align*}
     z(r)^2=\frac{1}{\omega_{N}} \int_{\sn} w(r, \theta)^2 \dsn.
 \end{align*}

  Differentiating $z(r)^2$ with respect to $r$, we have
    \begin{align*}
       2 z(r) z'(r) = \frac{1}{\omega_{N}} \int_{\sn} 2 w(r, \theta) w_r(r, \theta) \dsn, 
    \end{align*}
    and then using the Cauchy-Schwarz inequality, we deduce
    \begin{align*}
        (z z')^2 \le \left( \frac{1}{\omega_{N}} \int_{\sn} w^2 \dsn \right) \left( \frac{1}{\omega_{N}} \int_{\sn} w_r^2 \dsn \right) = z^2 \left( \frac{1}{\omega_{N}} \int_{\sn} w_r^2 \dsn \right). 
    \end{align*}
Assuming $z(r) \neq 0,$ we obtain
\begin{align*}
z'(r)^2 \le \frac{1}{\omega_{N}} \int_{\sn} w_r^2(r, \theta) \dsn.    
\end{align*}
Substituting the above, and using the previous Lemma~\ref{lem:gamma-properties}, we get
\begin{align*}
    \mathcal{D}^\psi_M(u)&\geq \omega_N \int_0^\infty  z'(r)^2 \Gamma_\psi^2(r) \psi^{N-1}(r) \dr \\&= \int_{\m} \Gamma_\psi^2 \vert{}\nabla_{g_{\psi}} z\vert{}^2 \,{\rm d}v_{g_\psi}\\&=\int_{\m}  \vert{}\nabla_{g_\psi} \tilde{u}\vert{}^2 \,{\rm d}v_{g_{\psi}}-\int_{\m}\left(-\frac{\Delta_{M_\psi} \, \Gamma_\psi}{\Gamma_\psi}\right)  \tilde{u}^2 \,{\rm d}v_{g_\psi}=\mathcal{D}_\m(\tilde{u}).
\end{align*}
\end{proof}

{\bf Proof of Theorem~\ref{thm:main-cartan-hadamard}.}
Now we can apply Theorem~\ref{stab-rad-hp-main} to $\tilde{u}$ and get \eqref{eq:main-cartan-hadamard} quantitatively. This says that if the deficit $\mathcal{D}^\psi_M(u)$ is very small in the general manifold $\cm$, then its radialization $\tilde{u}$ is close to the class of extremizer functions $\Phi_a$ in the corresponding model manifold $\m$. \hfill $\Box$

\medskip 

\begin{remark}\label{qn-rigidity}
{\rm
The inequality \eqref{eq:main-cartan-hadamard} shows that
\[
\mathcal{D}_{\cm}^{\psi}(u)\to0
\]
forces the radialization $\tilde{u}$ to converge to zero in the corresponding Lorentz norm on the model manifold $\m$, unless the Hardy term vanishes. This naturally raises the question of whether one can deduce, from \eqref{eq:main-cartan-hadamard}, the stronger convergence
\[
\|\tilde u-\Phi_a\|_{L^{2^*,\infty}(\m)}\to0,
\]
and, in turn, whether this implies
\[
\|u-\Phi_a\|_{L^{2^*,\infty}(\cm)}\to0.
\]
}
\end{remark}

\subsection{Non-quantitative rigidity result}
In view of Remark~\ref{qn-rigidity}, we establish that if such convergence holds, then the manifold $\cm$ must be isometric to the corresponding $\m.$ Before proving Theorem~\ref{th:rigidity}, we first establish auxiliary lemmas that constitute the main ingredients of its proof. First, we recall a straightforward lemma.

\begin{lemma}\label{first lemma}
Let $(\cm,g)$ be an $N$-dimensional Cartan--Hadamard manifold satisfying \eqref{curv}, let $\psi$ be given by \eqref{curvmod}, and let $(\m,g_\psi)$ be the associated model manifold. Write $\dvg = \eta(r,\theta)\,\dr\,\dsn$ in geodesic polar coordinates centered at $x_0$. If $\cm$ is not isometric to $\m$, then there exist $r_*>0$ and a nonempty open set $\Omega_0\subset\sn$ such that
$$
\eta(r,\theta)r^{N-1} > \psi(r)^{N-1} \qquad \text{for all } (r,\theta)\in (r_*,\infty)\times\Omega_0 .
$$
\end{lemma}

\medskip 

\begin{lemma}\label{second lemma}
There exists a sequence of smooth, nonnegative functions
$\{g_k\}_{k\in\mathbb N}\subset C_c^\infty(\Omega_0)$, where
$\Omega_0\Subset S^{N-1}$, such that the following properties hold:
\begin{itemize}
\item[(i)] $g_k$ is supported in $\Omega_0$ for every $k\in\mathbb N$;

\item[(ii)] $g_k$ is normalized in $L^2(\mathbb{S}^{N-1})$, namely,
\[
\frac{1}{\omega_N}\int_{\mathbb{S}^{N-1}}|g_k(\theta)|^2\,\dsn=1;
\]

\item[(iii)] the sequence $\{g_k\}$ concentrates its $L^2$-mass on
sets of vanishing measure, and consequently
\[
\|g_k\|_{L^{2^*,\infty}(\mathbb{S}^{N-1})}\longrightarrow\infty
\qquad\text{as }k\to\infty.
\]
\end{itemize}
Here $\omega_N=|\mathbb{S}^{N-1}|$ denotes the $(N-1)$-dimensional volume of
the unit sphere.
\end{lemma}

\begin{proof}
    Let $\theta_0$ be a point which is interior to $\Omega_0 \subset \mathbb{S}^{N-1}$. We equip $\mathbb{S}^{N-1}$ with its standard round metric $h$. Let $\text{Exp}_{\theta_0} : T_{\theta_0}\mathbb{S}^{N-1} \to \mathbb{S}^{N-1}$ denote the exponential map at $\theta_0$. By identifying $T_{\theta_0}\mathbb{S}^{N-1}$ with $\mathbb{R}^{N-1}$, there exists an injectivity radius $r_0 > 0$ such that $\text{Exp}_{\theta_0}$ is a diffeomorphism from the ball $B_{r_0}(0) \subset \mathbb{R}^{N-1}$ onto its image in $\mathbb{S}^{N-1}$. We can choose $r_0$ small enough such that the closure of $\text{Exp}_{\theta_0}(B_{r_0}(0))$ is contained within $\Omega_0$.

In these normal coordinates, the surface measure $d\sigma$ takes the local form: $$d\sigma = \varrho(x)\; \dx,$$ where $\dx$ is the standard Lebesgue measure on $\mathbb{R}^{N-1}$. The Jacobian density $\varrho(x)$ is smooth, and because these are normal coordinates, $\varrho(0) = 1$. By shrinking $r_0$ if necessary, we can guarantee that for all $x \in B_{r_0}(0)$, we have:$$\frac{1}{2} \le \varrho(x) \le 2.$$

\textbf{Definition of the Sequence $g_k(\theta)$}: Choose a smooth, non-negative bump function $\phi \in C_c^\infty(\mathbb{R}^{N-1})$ such that:
\begin{itemize}
    \item $\text{supp}(\phi) \subset B_1(0)$,
    \item $0 \le \phi(x) \le 1$ for all $x$,
    \item $\phi(x) = 1$ on $B_{1/2}(0)$.
\end{itemize}

For integers $k > \frac{1}{r_0}$, define the sequence of functions locally on $B_{r_0}(0)$ as:$$f_k(x) = C_k k^{\frac{N-1}{2}} \phi(kx),$$where $C_k > 0$ is a normalization constant to be determined. We then define $g_k : \mathbb{S}^{N-1} \to \mathbb{R}$ by transferring $f_k$ to the sphere:$$g_k(\theta) = \begin{cases} f_k(\text{Exp}_{\theta_0}^{-1}(\theta)) & \text{for } \theta \in \text{Exp}_{\theta_0}(B_{r_0}(0)), \\ 0 & \text{otherwise}.\end{cases}$$

\textbf{Proof of $(i)$ (Support strictly in $\Omega_0$)}: The function $\phi(kx)$ is supported in the set $\{x \in \mathbb{R}^{N-1} : \vert{}kx\vert{} < 1\} = B_{1/k}(0)$. For $k > \frac{1}{r_0}$, the ball $B_{1/k}(0)$ is strictly contained within $B_{r_0}(0)$. Consequently, the support of $g_k$ on the sphere satisfies:$$\text{supp}(g_k) \subset \text{Exp}_{\theta_0}(B_{1/k}(0)) \subset \text{Exp}_{\theta_0}(B_{r_0}(0)) \subset \subset \Omega_0$$Since $g_k$ is the composition of smooth functions and smoothly extends to zero outside the patch, $g_k \in C_c^\infty(\Omega_0)$ and is non-negative. Hence $(i)$ is proved. 

\medskip 

\textbf{Proof $(ii)$ ($L^2$ Normalization)}: We require $\int_{\mathbb{S}^{N-1}} \vert{}g_k(\theta)\vert{}^2 \dsn = \omega_N$. Computing the integral in normal coordinates yields:$$\int_{\mathbb{S}^{N-1}} \vert{}g_k(\theta)\vert{}^2 \; \dsn = \int_{B_{1/k}(0)} C_k^2 k^{N-1} \vert{}\phi(kx)\vert{}^2 \varrho(x) \; \dx$$Applying the change of variables $y = kx$, which gives $\dx = k^{-(N-1)}\;\dy.$, the integral becomes:$$\int_{\mathbb{S}^{N-1}} \vert{}g_k(\theta)\vert{}^2 \dsn = C_k^2 \int_{B_1(0)} \vert{}\phi(y)\vert{}^2 \varrho\left(\frac{y}{k}\right)\dy.$$ 

In order to prove $(ii)$ we set:$$C_k = \left( \frac{\omega_N}{\int_{B_1(0)} \vert{}\phi(y)\vert{}^2 \varrho\left(\frac{y}{k}\right)\dy} \right)^{1/2}.$$

Since $\varrho$ is smooth and $\varrho(0)=1$, the integrand $\vert{}\phi(y)\vert{}^2 \varrho\left(\frac{y}{k}\right)$ is dominated by $2\vert{}\phi(y)\vert{}^2$. By the Dominated Convergence Theorem, as $k \to \infty$:$$\lim_{k \to \infty} \int_{B_1(0)} \vert{}\phi(y)\vert{}^2 \varrho\left(\frac{y}{k}\right)\;\dy = \int_{B_1(0)} \vert{}\phi(y)\vert{}^2\dy > 0.$$
Thus, $C_k$ is a sequence of bounded, strictly positive constants converging to a finite limit $C_\infty > 0$. In particular, there exists $c_0 > 0$ such that $C_k \ge c_0$ for all sufficiently large $k$.

\medskip 

\textbf{Proof of $(iii)$ (Blow-up of the Weak $L^{2^*, \infty}$ Norm)}: The weak Marcinkiewicz norm on $(\mathbb{S}^{N-1}, d\sigma)$ is given by:$$\Vert{}g_k\Vert{}_{L^{2^*, \infty}(\mathbb{S}^{N-1})} = \sup_{t > 0} t \left[ \sigma\left(\{ \theta \in \mathbb{S}^{N-1} : g_k(\theta) > t \}\right) \right]^{\frac{1}{2^*}}$$where $2^* = \frac{2N}{N-2}$. To show this supremum goes to infinity, we evaluate the argument at a specific sequence of height thresholds $t_k$. By construction, $\phi(kx) = 1$ for $x \in B_{1/(2k)}(0)$. Therefore, for any $\theta \in \text{Exp}_{\theta_0}\left(B_{1/(2k)}(0)\right)$, we have $g_k(\theta) = C_k k^{\frac{N-1}{2}}$. We choose our threshold as:$$t_k = \frac{1}{2} C_k k^{\frac{N-1}{2}}$$For this threshold, the super-level set $\{ \theta \in \mathbb{S}^{N-1} : g_k(\theta) > t_k \}$ clearly contains the geodesic ball $\text{Exp}_{\theta_0}\left(B_{1/(2k)}(0)\right)$. The surface measure of this set is bounded below by:$$\sigma\left(\{ g_k > t_k \}\right) \ge \int_{B_{1/(2k)}(0)} \varrho(x) \dx$$ Because $\varrho(x) \ge \frac{1}{2}$ on the local patch, we obtain:$$\sigma\left(\{ g_k > t_k \}\right) \ge \frac{1}{2} \int_{B_{1/(2k)}(0)} 1 \dx = \frac{v_{N-1}}{2} \frac{1}{(2k)^{N-1}} = \frac{v_{N-1}}{2^N} k^{-(N-1)}$$where $v_{N-1}$ is the volume of the unit ball in $\mathbb{R}^{N-1}$. Now we substitute $t_k$ and the lower bound of the measure into the definition of the weak norm:$$\Vert{}g_k\Vert{}_{L^{2^*, \infty}} \ge t_k \left[ \sigma\left(\{ g_k > t_k \}\right) \right]^{\frac{1}{2^*}} \ge \left( \frac{C_k}{2} k^{\frac{N-1}{2}} \right) \left( \frac{v_{N-1}}{2^N} k^{-(N-1)} \right)^{\frac{N-2}{2N}}$$Grouping the leading constants into a term $K_k = \frac{C_k}{2} \left( \frac{v_{N-1}}{2^N} \right)^{\frac{N-2}{2N}}$, we see that $K_k \ge K_0 > 0$ for large $k$. Next, we observe that the total scaling exponent of $k$ is $\frac{N-1}{N}$.

This allows us to bound the weak norm from below by:$$\Vert{}g_k\Vert{}_{L^{2^*, \infty}(\mathbb{S}^{N-1})} \ge K_k k^{\frac{N-1}{N}}$$Since $N \ge 3$, the exponent $\frac{N-1}{N}$ satisfies $\frac{N-1}{N} \ge \frac{2}{3} > 0$. Because the exponent is strictly positive, the term $k^{\frac{N-1}{N}} \to \infty$ as $k \to \infty$. Thus, the weak norm blows up to infinity, fulfilling the final condition.
    
\end{proof}

{\bf Proof of Theorem~\ref{th:rigidity}.} 
We proceed by contradiction. Assume $\cm$ is not isometric to $\m$. By Lemma~\ref{first lemma}, there is a compact interval $I\subset (r_*,\infty)$ and a compact region $\Omega_0 \subset \sn$ where $\eta(r, \theta) r^{N-1} \geq (1+\epsilon)\psi(r)^{N-1}.$ The proof is divided into three steps. 
    
\medskip 
  
  \noindent\textbf{Step 1:} By Lemma~\ref{second lemma}, there exists a sequence
$\{g_k\}_{k\in\mathbb N}\subset C_c^\infty(\Omega_0)$ of nonnegative
functions such that

$$
\frac{1}{\omega_N}\int_{\mathbb S^{N-1}} |g_k(\theta)|^2\,d\sigma=1,
\qquad
\|g_k\|_{L^{2^*,\infty}(\mathbb S^{N-1})}\longrightarrow\infty.
$$

Moreover, $g_k$ concentrates on subsets of
$\Omega_0$ whose measure tends to zero. We define the test functions

$$
u_k(r,\theta):=\Phi(r)g_k(\theta).
$$

    {\bf Step 2:} The  radialization of $u_k$ is exactly $\Phi(r)$. In particular, $$\tilde{u}_k(r) = \left( \frac{1}{\omega_{N}} \int_{\mathbb{S}^{N-1}} \big\vert{} \Phi(r) g_k(\theta) \big\vert{}^2 \dsn \right)^{1/2} = \Phi(r) \left( \frac{1}{\omega_N} \int_{\mathbb{S}^{N-1}} \vert{}g_k(\theta)\vert{}^2 \dsn \right)^{1/2} = \Phi(r).$$Therefore, the deviation on the model manifold is precisely zero, i.e., $$ \lim_{k \rightarrow \infty}\vert{}\vert{}\tilde{u}_k - \Phi\vert{}\vert{}_{L^{2^*, \infty}(\m)} = 0.$$
    
 {\bf Step 3:} The hypothesis gives that $\vert{}\vert{}u_k - \Phi\vert{}\vert{}_{L^{2^*, \infty}(\cm)} \to 0,$ as $k \to \infty.$ Since $\big\|\Phi\big\|_{L^{2^*,\infty}(\cm)} <\infty,$ the quasi-triangle inequality requires that $\vert{}\vert{}u_k\vert{}\vert{}_{L^{2^*, \infty}(\cm)}$ be uniformly bounded.
    
     We bound $\vert{}\vert{}u_k\vert{}\vert{}_{L^{2^*, \infty}(M)}$ from below. Let $c_{0} = \min_{r \in I} \Phi(r) > 0$, where $I$ is the same as in Lemma~\ref{first lemma}. For any $s > 0$, define the superlevel set on the sphere $E_k(s) = \{\theta \in \Omega_0 : g_k(\theta) > s\}$. On the subset $I \times E_k(s) \subset {\cm}$, we have $u_k(r, \theta) > c_0 s$. Evaluating the volume of this subset under the metric of $\cm$:$$\mu_{\cm}(I \times E_k(s)) = \int_I \int_{E_k(s)} r^{N-1}\eta(r, \theta) \dsn \dr \geq \int_I \int_{E_k(s)} (1+\epsilon)\psi(r)^{N-1} \dsn \dr = C_1 \vert{}E_k(s)\vert{}$$ where $C_1 = (1+\epsilon) \int_I \psi(r)^{N-1} \dr > 0$.
    
 \medskip 
    
From the definition of  Marcinkiewicz norm:$$\vert{}\vert{}u_k\vert{}\vert{}_{L^{2^*, \infty}(\cm)} = \sup_{t > 0} t \cdot \mu_{\cm}\big(\{u_k > t\}\big)^{1/2^*},$$$$\vert{}\vert{}u_k\vert{}\vert{}_{L^{2^*, \infty}(\cm)} \geq \sup_{s > 0} (c_0 s) \cdot \mu_\cm\big(I \times E_k(s)\big)^{1/2^*} \geq c_0 C_1^{1/2^*} \sup_{s > 0} s \vert{}E_k(s)\vert{}^{1/2^*}.$$The term $\sup_{s > 0} s \vert{}E_k(s)\vert{}^{1/2^*}$ is exactly $\vert{}\vert{}g_k\vert{}\vert{}_{L^{2^*, \infty}(\mathbb{S}^{N-1})}$. Because we choose $g_k$ to be such that its weak norm goes to infinity, we conclude 
$$
\lim_{k \to \infty} \vert{}\vert{}u_k\vert{}\vert{}_{L^{2^*, \infty}(\cm)} = \infty.
$$
This directly contradicts the deduction that $\vert{}\vert{}u_k\vert{}\vert{}_{L^{2^*, \infty}(\cm)}$ is uniformly bounded. The contradiction shows that $\cm$ must be isometric to $\m$. This completes the proof. 
 \hfill $\Box$


\section{Oscillation stability: proof of Theorem~\ref{wg-stab-rad-hp}}\label{stab-hp-osc}

Throughout this section, $(\m,g_{\psi})$ is an $N$-dimensional Riemannian model with $N\geq 2$, and
\[
\Phi(r)=r^{\frac12}(\psi(r))^{-\frac{N-1}{2}}
\]
is the extremal profile. For $u\in C_c^\infty(\m\setminus\{x_0\})$ we write
\[
h:=\frac{u}{\Phi}=\frac{(\psi(r))^{\frac{N-1}{2}}\,u}{r^{\frac12}} .
\]

\subsection{The weighted Poincar\'e--Hardy deficit}
We first record the ground state representation of the Poincar\'e--Hardy deficit $\mathcal{D}_{\m}$ defined in \eqref{deficit-model}. A direct computation in polar coordinates shows that $\Phi$ is a positive solution of $-\Delta_{g}\Phi=W\,\Phi$ in $\m\setminus\{x_0\}$, where $W$ is the weight appearing in \eqref{deficit-model}. Consequently (see also \eqref{ph_def}), for every $u\in C_c^\infty(\m\setminus\{x_0\})$,
\begin{equation}\label{eq:gs-rep}
\mathcal{D}_{\m}(u)=\int_{\m}\Phi^2\,\Big|\gradg\Big(\frac{u}{\Phi}\Big)\Big|^2\dvg
=\int_{\m}\frac{r}{(\psi(r))^{N-1}}\,|\gradg h|^2\dvg .
\end{equation}
 
 We recall the following definition:
\begin{definition}\label{def:weighted-deficit}
Let $a>1$. For $u\in C_c^\infty(\m\setminus\{x_0\})$, the \emph{weighted Poincar\'e--Hardy deficit} is
\begin{equation}\label{weight-defi-hp}
\mathcal{D}_{\m}^{w_a}(u)
:= \int_{\m}
\frac{r\,(1+|\ln r|)^a}{(\psi(r))^{N-1}} \left| \gradg\left(\frac{(\psi(r))^{\frac{N-1}{2}}\, u }{r^{\frac{1}{2}}}\right)\right|^2 \dvg .
\end{equation}
\end{definition}
 
The functional $\mathcal{D}_{\m}^{w_a}$ is a weighted version of $\mathcal{D}_{\m}$. The logarithmic weight is dictated by the one-dimensional reduction in radial coordinates combined with the Cauchy--Schwarz inequality used in the proof of Theorem~\ref{wg-stab-rad-hp}: for $a>1$, the function $\big(r(1+|\ln r|)^a\big)^{-1}$ is integrable both near $r=0$ and near $r=\infty$. This is what allows $\mathcal{D}_{\m}^{w_a}$ to control radial oscillations relative to the family of formal extremizers $\{\Phi_b\}_{b\in\mathbb{R}}$.
 
Since $(1+|\ln r|)^a\ge 1$ for all $r>0$, we have
\[
\frac{r}{(\psi(r))^{N-1}} \leq \frac{r\,(1+|\ln r|)^a}{(\psi(r))^{N-1}} \qquad \text{for all } r>0,
\]
and therefore, by \eqref{eq:gs-rep},
\begin{equation}\label{eq:deficit-comparison-weighted}
0 \leq \mathcal{D}_{\m}(u) \leq \mathcal{D}_{\m}^{w_a}(u)
\qquad \text{for all } u\in C_c^\infty(\m\setminus\{x_0\}).
\end{equation}

\subsection{Proof of Theorem~\ref{wg-stab-rad-hp}}

\begin{proof}[Proof of Theorem~\ref{wg-stab-rad-hp}]
Since $u$ is radial, so is $h$. Let $r_1,r_2\in(0,\infty)$, and assume without loss of generality that $r_1<r_2$. By the fundamental theorem of calculus and the Cauchy--Schwarz inequality,
\begin{align}\label{eq:osc-cs}
|h(r_1)-h(r_2)|
\leq \int_{r_1}^{r_2} |h'(r)| \,\dr
\leq \left( \int_{r_1}^{r_2} \frac{\dr}{r \,(1+|\ln r|)^a} \right)^{1/2}
\left( \int_{r_1}^{r_2} r \,(1+|\ln r|)^a \, |h'(r)|^2 \,\dr \right)^{1/2}.
\end{align}
 
For the first factor, the substitution $t=\ln r$ gives
\[
\int_{r_1}^{r_2} \frac{\dr}{r \,(1+|\ln r|)^a}
\leq \int_{0}^{\infty} \frac{\dr}{r\,(1+|\ln r|)^a}
= \int_{-\infty}^{\infty} \frac{\dt}{(1+|t|)^a}
= \frac{2}{a-1},
\]
which is finite since $a>1$.
 
For the second factor, since $\dvg=(\psi(r))^{N-1}\,\dr\,\dsn$ and $|\gradg h|=|h'(r)|$ for radial $h$, we have
\[
\int_{r_1}^{r_2} r \,(1+|\ln r|)^a \, |h'(r)|^2 \,\dr
\leq \frac{1}{\omega_N}\int_{\m} \frac{r \,(1+|\ln r|)^a}{(\psi(r))^{N-1}} \, |\gradg h|^2 \dvg
= \frac{1}{\omega_N}\,\mathcal{D}_{\m}^{w_a}(u).
\]
 
Inserting both bounds into \eqref{eq:osc-cs}, we obtain
\[
|h(r_1)-h(r_2)| \leq \omega_N^{-1/2}\sqrt{\frac{2}{a-1}}\,\big(\mathcal{D}_{\m}^{w_a}(u)\big)^{1/2},
\]
which is \eqref{hp-stab-prep}.
\end{proof}

\subsection{Optimality of the weight}

Theorem~\ref{wg-stab-rad-hp} shows that the oscillation of $u/\Phi$ is controlled by the weighted deficit $\mathcal{D}_{\m}^{w_a}(u)$. It is natural to ask whether the unweighted deficit suffices.
 
\smallskip
\noindent\textbf{Question.} \textit{Does an estimate of the form \eqref{hp-stab-prep} hold with $\mathcal{D}_{\m}^{w_a}(u)$ replaced by the Poincar\'e--Hardy deficit $\mathcal{D}_{\m}(u)$?}
\smallskip
 
For radial $u$, the representation \eqref{eq:gs-rep} in polar coordinates gives
\[
\mathcal{D}_{\m}(u)=\omega_N\int_0^\infty r\,\big[h'(r)\big]^2\,\dr .
\]
Hence an affirmative answer would require a constant $C>0$ such that, for every $u\in C_c^\infty((0,\infty))$ and all $s,t\in(0,\infty)$,
\begin{equation}\label{hp-stab-prep-counter}
\left|u(s)\, s^{-\frac{1}{2}}(\psi(s))^{\frac{N-1}{2}}-u(t)\, t^{-\frac{1}{2}}(\psi(t))^{\frac{N-1}{2}}\right|
\leq C \left(\int_{0}^\infty r\left[\Big(u(r)\,r^{-\frac{1}{2}}(\psi(r))^{\frac{N-1}{2}}\Big)'\right]^2 \dr \right)^{1/2}.
\end{equation}
The following proposition shows that no such estimate holds.
 
\begin{proposition}\label{wg-def-np}
There is no constant $C > 0$ such that \eqref{hp-stab-prep-counter} holds for every $u\in C_c^\infty((0,\infty))$ and all $s, t \in (0,\infty)$.
\end{proposition}
 
\begin{proof}
Fix $\phi\in C_c^\infty(\mathbb{R})$ with $\operatorname{supp}\phi\subset[-1,1]$ and $\phi(0)=1$. For $n\geq 1$, define $u_n\in C_c^\infty((0,\infty))$ by
\[
u_n(r):=\sqrt{n}\;r^{\frac{1}{2}}(\psi(r))^{-\frac{N-1}{2}}\,\phi\!\left(\frac{\ln r}{n}\right),
\]
so that $h_n(r):=u_n(r)\,r^{-\frac12}(\psi(r))^{\frac{N-1}{2}}=\sqrt{n}\,\phi(\ln r/n)$, which is supported in $[e^{-n},e^n]$.
 
\emph{Left-hand side.} Choose $s_n=e^{-n}$ and $t_n=1$. Since $\phi(-1)=0$ and $\phi(0)=1$,
\[
|h_n(s_n)-h_n(t_n)| = \sqrt{n}\,|\phi(-1)-\phi(0)| = \sqrt{n}\longrightarrow\infty .
\]
 
\emph{Right-hand side.} Since $h_n'(r)=n^{-1/2}\,r^{-1}\,\phi'(\ln r/n)$, the substitution $\tau=\ln r/n$ gives
\[
\int_0^\infty r\,\big[h_n'(r)\big]^2\,\dr
=\frac{1}{n}\int_0^\infty \Big[\phi'\Big(\frac{\ln r}{n}\Big)\Big]^2\,\frac{\dr}{r}
=\int_{\mathbb{R}}\big(\phi'(\tau)\big)^2\,\mathrm{d}\tau ,
\]
which is independent of $n$. Thus the right-hand side of \eqref{hp-stab-prep-counter} remains bounded while the left-hand side tends to infinity, so \eqref{hp-stab-prep-counter} cannot hold.
\end{proof}
 
\begin{remark}
{\rm
Proposition~\ref{wg-def-np} shows that the unweighted Poincar\'e--Hardy deficit does not provide uniform control of the oscillation of $u/\Phi$, so the question above has a negative answer. This justifies the use of the weighted deficit \eqref{weight-defi-hp} in Theorem~\ref{wg-stab-rad-hp}. Note that for the functions $u_n$ constructed above, $\mathcal{D}_{\m}^{w_a}(u_n)\to\infty$, in agreement with Theorem~\ref{wg-stab-rad-hp}.
}
\end{remark}
 
\begin{remark}\label{wei-comp-rem}
{\rm
Let $a>1$, and let $\{u_n\}\subset C_{c,\mathrm{rad}}^\infty(\m\setminus\{x_0\})$ satisfy $\mathcal{D}_{\m}^{w_a}(u_n)\to 0$ as $n\to\infty$. By Theorem~\ref{wg-stab-rad-hp},
\[
\sup_{r_1,r_2>0}\left|\frac{u_n}{\Phi}(r_1)-\frac{u_n}{\Phi}(r_2)\right|
\leq \omega_N^{-1/2}\sqrt{\frac{2}{a-1}}\,\big(\mathcal{D}_{\m}^{w_a}(u_n)\big)^{1/2}\longrightarrow 0,
\]
that is, the oscillation of $u_n/\Phi$ tends to zero uniformly, and $u_n/\Phi$ is nearly constant for large $n$.
}
\end{remark}

\subsection{Nonradial functions}

We now extend the oscillation estimate to nonradial functions. For $u\in C_c^\infty(\m\setminus\{x_0\})$ and $z=(r,\theta)\in\m\setminus\{x_0\}$, set
$$
h(z) := \frac{u(r,\theta)}{\Phi(r)},
\qquad
\bar{h}(r) := \frac{1}{\omega_N}\int_{\sn}h(r,\theta)\,\dsn .
$$
Since $\Phi$ is radial, $\bar h=\bar u/\Phi$, where $\bar u$ is the spherical average \eqref{rad}.
 
\begin{proposition}\label{wg-stab-nrad-hp}
Let $(\m,g_\psi)$ be an $N$-dimensional Riemannian model with $N\geq 2$, let $a>1$, and let $u \in C_c^\infty(\m \setminus \{x_0\})$. Then, for all $r_1,r_2\in(0,\infty)$,
\begin{equation}\label{hp-stab-prep-nrad}
|\bar{h}(r_1)-\bar{h}(r_2)|^2
+ \int_{\m}\frac{r \,(1+|\ln r|)^a}{(\psi(r))^{N+1}}\,|h(r,\theta)-\bar{h}(r)|^2\dvg
\leq \max\left\{\frac{2}{\omega_N(a-1)}, \frac{1}{N-1} \right\} \mathcal{D}_{\m}^{w_a}(u).
\end{equation}
\end{proposition}
 
\begin{proof}
We use the orthogonal decomposition of the gradient in polar coordinates,
\begin{equation}\label{eq:grad-split}
|\gradg h|^2 = |\partial_r h|^2 + \frac{1}{(\psi(r))^2}\,|\nabla_{\sn} h|^2 ,
\end{equation}
and write $w_a(r):=(1+|\ln r|)^a$.
 
\emph{Radial part.} Since $\bar h$ is radial, the argument in the proof of Theorem~\ref{wg-stab-rad-hp} (namely \eqref{eq:osc-cs} and the bound on its first factor) yields, for $r_1<r_2$,
$$
|\bar{h}(r_1)-\bar{h}(r_2)|^2
\leq \frac{2}{a-1}\int_{r_1}^{r_2} r\,w_a(r)\,|\bar h'(r)|^2\,\dr .
$$
By the Cauchy--Schwarz (or Jensen) inequality on $\sn$,
$$
|\bar h'(r)|^2=\left|\frac{1}{\omega_N}\int_{\sn}\partial_r h(r,\theta)\,\dsn\right|^2
\leq \frac{1}{\omega_N}\int_{\sn}|\partial_r h(r,\theta)|^2\,\dsn .
$$
Combining these inequalities and using Fubini's theorem together with $\dvg=(\psi(r))^{N-1}\dr\,\dsn$, we obtain
\begin{equation}\label{hp-stab-nr-prep-1}
|\bar{h}(r_1)-\bar{h}(r_2)|^2
\leq \frac{2}{\omega_N(a-1)}\int_{\m} \frac{r\,w_a(r)}{(\psi(r))^{N-1}}\,|\partial_r h|^2\dvg .
\end{equation}
 
\emph{Angular part.} For fixed $r>0$, the Poincar\'e inequality on $\sn$ (whose first nonzero eigenvalue of $-\Delta_{\sn}$ is $N-1$) gives
$$
\int_{\sn} |h(r,\theta)-\bar{h}(r)|^2\,\dsn \leq \frac{1}{N-1} \int_{\sn} |\nabla_{\sn }h(r,\theta) |^2\,\dsn .
$$
Multiplying by $r\,w_a(r)\,(\psi(r))^{-2}$, integrating in $r\in(0,\infty)$, and using $\dvg=(\psi(r))^{N-1}\dr\,\dsn$, we get
\begin{equation}\label{hp-stab-nr-prep-2}
\int_{\m}\frac{r \,w_a(r)}{(\psi(r))^{N+1}}\, |h(r,\theta)-\bar{h}(r)|^2\dvg
\leq \frac{1}{N-1} \int_{\m}\frac{r \,w_a(r)}{(\psi(r))^{N-1}}\, \frac{1}{(\psi(r))^2}\,|\nabla_{\sn }h |^2\dvg .
\end{equation}
 
\emph{Conclusion.} Adding \eqref{hp-stab-nr-prep-1} and \eqref{hp-stab-nr-prep-2} and using \eqref{eq:grad-split}, we obtain
$$
|\bar{h}(r_1)-\bar{h}(r_2)|^2
+ \int_{\m}\frac{r \,w_a(r)}{(\psi(r))^{N+1}}\,|h-\bar{h}|^2\dvg
\leq \max\left\{\frac{2}{\omega_N(a-1)}, \frac{1}{N-1} \right\}\int_{\m}\frac{r\,w_a(r)}{(\psi(r))^{N-1}}\,|\gradg h|^2\dvg ,
$$
and the right-hand side equals $\max\left\{\frac{2}{\omega_N(a-1)}, \frac{1}{N-1} \right\}\mathcal{D}_{\m}^{w_a}(u)$ by \eqref{weight-defi-hp}. This proves \eqref{hp-stab-prep-nrad}.
\end{proof}

\begin{remark}\label{rem:annulus-stability}
{\rm
Let $(\m,g_\psi)$ be an $N$-dimensional Riemannian model with $N\geq 2$, let $a>1$, and fix $0<r_0<r_1$. Set
$$
A:=B_{r_1}(x_0)\setminus \overline{B_{r_0}(x_0)} .
$$
Since $\psi$ is continuous and positive on $[r_0,r_1]$, there exist constants $0<c_A\le C_A<\infty$, depending only on $a$, $\psi$, $r_0$, $r_1$, and $N$, such that
$$
c_A \le \frac{r\,(1+|\ln r|)^a}{(\psi(r))^{N+1}} \le C_A \qquad \text{for all } r\in[r_0,r_1].
$$
Let $\{u_n\}\subset C_c^\infty(A)$ satisfy $\mathcal{D}_{\m}^{w_a}(u_n)\to 0$ as $n\to\infty$, and write $h_n:=u_n/\Phi$ and $\tilde h_n$ for its spherical average. Proposition~\ref{wg-stab-nrad-hp} then yields the following two conclusions.

\smallskip
\noindent\emph{(i) Angular deviation.} The second term on the left-hand side of \eqref{hp-stab-prep-nrad}, together with the lower bound $c_A$, gives
$$
\int_A |h_n-\bar h_n|^2\dvg
\le \frac{1}{c_A}\max\left\{\frac{2}{\omega_N(a-1)}, \frac{1}{N-1} \right\}\mathcal{D}_{\m}^{w_a}(u_n)\longrightarrow 0 .
$$
Thus $h_n$ is close to its spherical average in $L^2(A)$.

\smallskip
\noindent\emph{(ii) Radial oscillation.} The first term on the left-hand side of \eqref{hp-stab-prep-nrad} gives
$$
\sup_{\rho_1,\rho_2\in(r_0,r_1)}|\bar h_n(\rho_1)-\bar h_n(\rho_2)|
\le \max\left\{\frac{2}{\omega_N(a-1)}, \frac{1}{N-1} \right\}^{1/2}\big(\mathcal{D}_{\m}^{w_a}(u_n)\big)^{1/2}\longrightarrow 0 ,
$$
so the spherical averages $\bar h_n$ are nearly constant on $(r_0,r_1)$.

\smallskip
Combining (i) and (ii), for any fixed $\rho\in(r_0,r_1)$ we obtain
$$
\int_A \Big|\frac{u_n}{\Phi}-\bar h_n(\rho)\Big|^2\dvg
\le 2\int_A |h_n-\bar h_n|^2\dvg + 2\,|A|\sup_{r\in(r_0,r_1)}|\bar h_n(r)-\bar h_n(\rho)|^2 \longrightarrow 0 ,
$$
where $|A|$ denotes the Riemannian volume of $A$. Since $\Phi$ is continuous and positive on the compact annulus $\overline A$, 
\begin{align*}
    \int_A|u_n-\bar h_n(\rho)\Phi|^2\dvg\le\big(\max_{\overline A}\Phi^2\big)\int_A\big|\tfrac{u_n}{\Phi}-\bar h_n(\rho)\big|^2\dvg\to0.
\end{align*}
In other words, if the weighted deficit is small, then $u_n$ is close in $L^2(A)$ to a multiple of the extremal profile $\Phi$. This is a stability statement for the Poincar\'e--Hardy identity \eqref{ph_def} for functions supported in a fixed annulus, including nonradial ones.

The restriction to an annulus comes from the weight in the angular term. The angular derivative enters $|\gradg h|^2$ through the factor $\psi^{-2}$, which is unbounded near the pole and decays at infinity. Consequently, the weight $r(1+|\ln r|)^a\psi^{-(N+1)}$ in \eqref{hp-stab-prep-nrad} is not comparable to a positive constant on all of $\m$. On a fixed annulus it is bounded above and below, which is what allows the conclusions above.
}
\end{remark}

\subsection{Remarks on the Poincar\'e inequality on the hyperbolic space}

We recall that, for $N\ge 2$, the classical Poincar\'e inequality on $\mathbb H^N$ states that
\begin{equation}\label{eq:poincare-classical}
\int_{\mathbb H^N}|\nabla_{\mathbb H^N}u|^2\, \dvgh
\geq \frac{(N-1)^2}{4}
\int_{\mathbb H^N}|u|^2\, \dvgh
\qquad \text{for all } u\in C_c^\infty(\mathbb H^N).
\end{equation}
By a standard density argument, \eqref{eq:poincare-classical} extends to all $u\in H^1(\mathbb H^N)$.
 
The constant $\frac{(N-1)^2}{4}$ is sharp; that is, it cannot be replaced by any larger constant. Equivalently, the bottom of the $L^2$-spectrum of the nonnegative Laplace--Beltrami operator $-\Delta_{\mathbb H^N}$ is
$$
\inf \sigma(-\Delta_{\mathbb H^N}) = \frac{(N-1)^2}{4}.
$$
In fact, the $L^2$-spectrum of $-\Delta_{\mathbb H^N}$ is purely continuous and
$$
\sigma(-\Delta_{\mathbb H^N}) = \left[\frac{(N-1)^2}{4},\infty\right).
$$
 
It is also well known that the optimal constant is not attained in $H^1(\mathbb H^N)$: equality holds in \eqref{eq:poincare-classical} if and only if $u\equiv 0$. Thus, although $\frac{(N-1)^2}{4}$ belongs to the spectrum of $-\Delta_{\mathbb H^N}$, it is not an $L^2$-eigenvalue. Nevertheless, the spectral threshold admits a positive radial generalized eigenfunction. More precisely, let $r=d_{\mathbb H^N}(x,x_0)$ denote the hyperbolic distance from a fixed point $x_0\in\mathbb H^N$. Then there exists a positive radial solution $\kappa$ of
$$
-\Delta_{\mathbb H^N}\kappa = \frac{(N-1)^2}{4}\kappa
\qquad\text{in }\mathbb H^N,
$$
which is smooth at the origin and satisfies (see \cite{AFB, EBD})
$$
\kappa(r)\asymp (1+r)\,e^{-\frac{N-1}{2}r},
\qquad r \geq 0.
$$
Here $f(r)\asymp g(r)$ means that the ratio $f(r)/g(r)$ is bounded above and below by positive constants. More precisely, for a suitable constant $C_N>0$,
$$
\kappa(r)\sim C_N\,r\,e^{-\frac{N-1}{2}r}
\qquad\text{as }r\to\infty.
$$
Despite its exponential decay, $\kappa$ does not belong to $L^2(\mathbb H^N)$, because of the exponential growth of the hyperbolic volume element. Hence $\kappa$ is a generalized eigenfunction rather than an $L^2$-eigenfunction. This gives a spectral explanation of both the sharpness of the Poincar\'e constant and the non-attainment of equality in $H^1(\mathbb H^N)$.
 
Taking $\psi(r)=\sinh r$ in Theorem~\ref{hp-cartan}, we obtain, for all $u\in C_c^\infty(\mathbb{H}^N\setminus\{x_0\})$,
\begin{equation}\label{eq:poincare-hardy-hyperbolic}
\int_{\mathbb{H}^N}|\nabla_{\mathbb{H}^N}u|^2\, \dvgh
-\frac{(N-1)^2}{4}\int_{\mathbb{H}^N}u^2\, \dvgh
\geq \frac14\int_{\mathbb{H}^N}\frac{u^2}{r^2}\, \dvgh
+\frac{(N-1)(N-3)}{4}
\int_{\mathbb{H}^N}\frac{u^2}{\sinh^2 r}\, \dvgh,
\end{equation}
where $r=d_{\mathbb{H}^N}(x,x_0)$ and $x_0\in\mathbb{H}^N$ is fixed.
 
As a consequence, the Poincar\'e deficit on $\mathbb{H}^N$ dominates the corresponding Poincar\'e--Hardy deficit. Indeed, define
$$
\mathcal{D}_{\mathrm{P}}(u)
:=
\int_{\mathbb{H}^N}|\nabla_{\mathbb{H}^N}u|^2\, \dvgh
-\frac{(N-1)^2}{4}
\int_{\mathbb{H}^N}u^2\, \dvgh.
$$
Then, for $N\geq 3$,
\begin{equation}\label{eq:deficit-comparison}
\mathcal{D}_{\mathrm{P}}(u) \geq \mathcal{D}_{\hn}(u) \qquad \text{for all } u \in H^1(\hn).
\end{equation}
 
Combining \eqref{eq:deficit-comparison} with Theorem~\ref{stab-nrad-hp-main}, we obtain a quantitative remainder for the Poincar\'e inequality on the hyperbolic space.
 
\begin{theorem}[Quantitative lower bound for the Poincar\'e deficit]
\label{thm:stability-poincare-hyperbolic}
Let $N\geq 3$, and for $u\in C_c^\infty(\mathbb H^N\setminus\{x_0\})$ let $\bar u$ denote the spherical average of $u$ about $x_0$. Then there exists a constant $C_N>0$, independent of $u$, such that
\begin{equation}\label{eq:quantitative-poincare}
\begin{aligned}
\int_{\mathbb H^N}|\nabla_{\mathbb H^N}u|^2\, \dvgh
-\frac{(N-1)^2}{4}\int_{\mathbb H^N}|u|^2\, \dvgh
\geq{}&
C_N\left(\int_{\mathbb H^N}\frac{\bar u^2}{r^2}\, \dvgh\right)
(\operatorname{dist}_{\mathbb H^N}(\bar u))^4\\
&+(N-1)\int_{\mathbb H^N}\frac{(u-\bar u)^2}{\sinh^2 r}\, \dvgh
\end{aligned}
\end{equation}
for every $u\in C_c^\infty(\mathbb H^N\setminus\{x_0\})$.
\end{theorem}
 
\begin{remark}
{\rm
For $N\geq 3$, estimate \eqref{eq:quantitative-poincare} provides a quantitative remainder for the sharp Poincar\'e inequality. This is consistent with the non-attainment of the optimal Poincar\'e constant and with the role of $\kappa$ as a minimizing profile. Indeed, the estimate controls the distance of the spherical average $\bar u$ from the formal extremal family only after multiplication by the weight
$$
\int_{\mathbb H^N}\frac{\bar u^2}{r^2}\, \dvgh.
$$
For any $L^2$-normalized minimizing sequence $\{u_j\}$ for the Poincar\'e inequality, the improved Poincar\'e--Hardy inequality \eqref{eq:poincare-hardy-hyperbolic} yields
$$
\int_{\mathbb H^N}\frac{\bar u_j^2}{r^2}\, \dvgh
\lesssim \mathcal{D}_{\mathrm{P}}(u_j)\longrightarrow 0.
$$
Hence the vanishing of the Poincar\'e deficit does not, by itself, force the normalized distance of $\bar u_j$ from the formal extremal family to vanish.
 
Moreover, the angular remainder controls the nonradial component only in the weighted space \\
 $L^2\big(\mathbb H^N,(\sinh r)^{-2}\, \dvgh\big)$, and therefore yields local rather than global coercivity. In fact, every $L^2$-normalized minimizing sequence for the Poincar\'e inequality converges to zero in $L^2_{\mathrm{loc}}$, which reflects the escape of mass to infinity. The stability estimate is thus compatible both with the non-attainment of the Poincar\'e constant and with the existence of a positive generalized eigenfunction at the bottom of the continuous spectrum.
}
\end{remark}

\begin{remark}
   {\rm From the expression
    \begin{equation*}
        \kappa(r)\asymp (1+r)\,e^{-\frac{N-1}{2}r},
\qquad r \geq 0,
    \end{equation*}
    we can deduce, through the polar integration and the asymptotic behavior of the $\sinh$ function, that the generalized eigenfunction $\kappa \in L^p(\mathbb{H}^N)$ for any $p>2$.
    Hence the Poincar\'e-Sobolev inequality (see\cite{MS})  immediately gives
    \begin{equation*}
        \int_{\mathbb H^N}|\nabla_{\mathbb H^N}u|^2\, \dvgh
-\frac{(N-1)^2}{4}\int_{\mathbb H^N}|u|^2\, \dvgh \geq C(N)\|u\|^2_{L^{2^*}(\mathbb{H}^N)} \geq C(N)\inf_{a \in \mathbb{R}}\|u-a \kappa\|^2_{L^{2^*}(\mathbb{H}^N)},
    \end{equation*}
    for some positive constant $C(N)$ depending only on the dimension $N$. 
    } 
\end{remark}


\section{Appendix: Alternative proofs of the Poincar\'e--Hardy inequality on the hyperbolic space}\label{app:alt-proofs}

In this appendix we give two alternative proofs of the sharp Poincar\'e--Hardy inequality on the hyperbolic space: one based on symmetrization and one based on a vector field (first-order factorization) argument. Throughout, $x_0\in\hn$ is a fixed pole, $r=d_{\hn}(x,x_0)$, and $\omega_N$ denotes the surface measure of $\mathbb S^{N-1}$.
 
The inequality was first obtained in \cite[Theorem~1.3]{ak-13} as a geometric relative Hardy inequality on manifolds of constant negative curvature. It was subsequently proved on $\hn$ in \cite[Theorem~2.1]{Gan-jfa} by means of the supersolution technique, and it was later formulated as an identity within the framework of Bessel pairs in \cite{FLLM, bgr-cvpde}. The arguments presented below are different from those in the works cited above.
 
\begin{proposition}\label{prop:hp-appendix}
Let $N\ge 3$. Then, for every $u\in C_c^\infty(\hn\setminus\{x_0\})$,
\begin{equation}\label{hp-in}
\int_{\hn} |\gradhn u|^2 \dv
\ge \frac{(N-1)^2}{4} \int_{\hn} u^2 \dv
+ \frac{1}{4} \int_{\hn} \frac{u^2}{r^2} \dv
+ \frac{(N-1)(N-3)}{4} \int_{\hn} \frac{u^2}{\sinh^2 r} \dv.
\end{equation}
\end{proposition}

\subsection{Proof via symmetrization}

\begin{proof}[Proof of Proposition~\ref{prop:hp-appendix}]
Let $u^\sharp$ denote the Schwarz symmetrization of $|u|$ on $\hn$ with respect to $x_0$, that is, the nonnegative, radially symmetric and nonincreasing function (in $r$) that is equimeasurable with $|u|$. Then $u^\sharp$ is Lipschitz continuous and compactly supported, and we write $u^\sharp=u^\sharp(r)$.
 
\smallskip
\noindent\emph{Step 1: A ground state representation for $u^\sharp$.}
In geodesic polar coordinates,
$$
\int_{\hn} |\gradhn u^\sharp|^2 \dv = \omega_N \int_0^\infty \big(u^\sharp_r\big)^2 \sinh^{N-1} r \,\dr .
$$
To factor out the exponential growth of the volume density, we set
$$
v(r) := (\sinh r)^{\frac{N-1}{2}}\,u^\sharp(r), \qquad r>0 .
$$
Then
$$
u^\sharp_r = (\sinh r)^{-\frac{N-1}{2}}\Big[\,v_r - \frac{N-1}{2}\,\coth r\; v\,\Big],
$$
and consequently
$$
\big(u^\sharp_r\big)^2 \sinh^{N-1} r
= v_r^2 - \frac{N-1}{2}\,\coth r\,(v^2)_r + \frac{(N-1)^2}{4}\,\coth^2 r\; v^2 .
$$
Since $u^\sharp$ is bounded and compactly supported, $v^2(r)\coth r = O(r^{N-2})$ as $r\to 0^+$ and $v$ vanishes for large $r$. As $N\ge 3$, an integration by parts gives
$$
-\frac{N-1}{2}\int_0^\infty \coth r\,(v^2)_r \,\dr
= -\frac{N-1}{2}\int_0^\infty \frac{v^2}{\sinh^2 r}\,\dr .
$$
Using the elementary identity $\coth^2 r = 1 + \sinh^{-2} r$, we have
$$
\frac{(N-1)^2}{4}\coth^2 r - \frac{N-1}{2}\,\frac{1}{\sinh^2 r}
= \frac{(N-1)^2}{4} + \frac{(N-1)(N-3)}{4}\,\frac{1}{\sinh^2 r}.
$$
Returning to the variable $u^\sharp$, we arrive at the identity
\begin{equation}\label{eq:app-ground-state}
\int_{\hn} |\gradhn u^\sharp|^2 \dv
= \omega_N \int_0^\infty v_r^2 \,\dr
+ \frac{(N-1)^2}{4} \int_{\hn} (u^\sharp)^2 \dv
+ \frac{(N-1)(N-3)}{4} \int_{\hn} \frac{(u^\sharp)^2}{\sinh^2 r} \dv .
\end{equation}
 
\smallskip
\noindent\emph{Step 2: The Hardy term.}
Since $v(r)=O(r^{\frac{N-1}{2}})$ as $r\to0^+$, we have $v(0)=0$, and the one-dimensional Hardy inequality yields
$$
\omega_N \int_0^\infty v_r^2 \,\dr
\ge \frac{\omega_N}{4} \int_0^\infty \frac{v^2}{r^2}\,\dr
= \frac{1}{4} \int_{\hn} \frac{(u^\sharp)^2}{r^2} \dv .
$$
Inserting this into \eqref{eq:app-ground-state}, we obtain
\begin{equation}\label{eq:app-hp-sharp}
\int_{\hn} |\gradhn u^\sharp|^2 \dv
\ge \frac{(N-1)^2}{4} \int_{\hn} (u^\sharp)^2 \dv
+ \frac{1}{4} \int_{\hn} \frac{(u^\sharp)^2}{r^2} \dv
+ \frac{(N-1)(N-3)}{4} \int_{\hn} \frac{(u^\sharp)^2}{\sinh^2 r} \dv .
\end{equation}
 
\smallskip
\noindent\emph{Step 3: Passage from $u^\sharp$ to $u$.}
By the P\'olya--Szeg\H{o} inequality on $\hn$,
$$
\int_{\hn} |\gradhn u|^2 \dv \ge \int_{\hn} |\gradhn u^\sharp|^2 \dv ,
$$
and, by equimeasurability,
$$
\int_{\hn} u^2 \dv = \int_{\hn} (u^\sharp)^2 \dv .
$$
Moreover, the weights $r^{-2}$ and $\sinh^{-2} r$ are radially symmetric and decreasing, and hence coincide with their own symmetrization. The Hardy--Littlewood rearrangement inequality therefore gives
$$
\int_{\hn} \frac{u^2}{r^2} \dv \le \int_{\hn} \frac{(u^\sharp)^2}{r^2} \dv ,
\qquad
\int_{\hn} \frac{u^2}{\sinh^2 r} \dv \le \int_{\hn} \frac{(u^\sharp)^2}{\sinh^2 r} \dv .
$$
Since all the coefficients on the right-hand side of \eqref{eq:app-hp-sharp} are nonnegative for $N\ge 3$, combining these relations with \eqref{eq:app-hp-sharp} yields \eqref{hp-in}.
\end{proof}

\subsection{Proof via the vector field method}

The second proof is based on the following elementary inequality.
 
\begin{lemma}\label{lem:vector-field}
Let $N \geq 2$ and  $X$ be a smooth vector field on $\hn\setminus\{x_0\}$. Then, for every $u\in C_c^\infty(\hn\setminus\{x_0\})$,
\begin{equation}\label{main inequality}
\int_{\hn}|\gradhn u|^2\dv \ge \int_{\hn} \big(\mathrm{div}\,X-|X|^2\big)\,u^2\dv .
\end{equation}
\end{lemma}
 
\begin{proof}
Expanding the square and integrating by parts (no boundary terms arise, since $u$ has compact support in $\hn\setminus\{x_0\}$), we obtain
\begin{align*}
0 \le \int_{\hn}|\gradhn u+uX|^2\dv
&=\int_{\hn} |\gradhn u|^2\dv+\int_{\hn}|X|^2u^2\dv+\int_{\hn}\big\langle \gradhn (u^2), X\big\rangle \dv\\
&=\int_{\hn} |\gradhn u|^2\dv+\int_{\hn}|X|^2u^2\dv-\int_{\hn}(\mathrm{div}\,X)\,u^2\dv ,
\end{align*}
which is \eqref{main inequality}.
\end{proof}
 
For a radial vector field $X=q(r)\,\partial_r$, where $\partial_r=\gradhn r$, one has
\begin{equation}\label{eq:radial-div}
\mathrm{div}\,X = q'(r) + (N-1)\coth r\; q(r), \qquad |X|^2=q(r)^2 .
\end{equation}
 
\begin{proof}[Proof of Proposition~\ref{prop:hp-appendix}]
We apply Lemma~\ref{lem:vector-field} with $X=q(r)\,\partial_r$, where
$$
q(r)=\frac{N-1}{2}\coth r-\frac{1}{2r}.
$$
Then
$$
q'(r) = -\frac{N-1}{2}\,\frac{1}{\sinh^2 r} + \frac{1}{2r^2},
\qquad
q(r)^2 = \frac{(N-1)^2}{4}\coth^2 r - \frac{N-1}{2}\,\frac{\coth r}{r} + \frac{1}{4r^2},
$$
and, by \eqref{eq:radial-div},
$$
\mathrm{div}\,X-|X|^2
= \frac{(N-1)^2}{4}\coth^2 r - \frac{N-1}{2}\,\frac{1}{\sinh^2 r} + \frac{1}{4r^2}
= \frac{(N-1)^2}{4}+\frac{1}{4r^2}+\frac{(N-1)(N-3)}{4\sinh^2 r},
$$
where we used again $\coth^2 r = 1+\sinh^{-2} r$. Substituting this expression into \eqref{main inequality} yields \eqref{hp-in}.
\end{proof}
 
\begin{remark}
{\rm 
Lemma~\ref{lem:vector-field} also recovers the two classical inequalities contained in \eqref{main inequality}.
\begin{enumerate}
\item[(i)] \emph{Poincar\'e inequality.} For $X=\frac{N-1}{2}\,\partial_r$, formula \eqref{eq:radial-div} gives
$\mathrm{div}\,X-|X|^2=\frac{(N-1)^2}{2}\coth r-\frac{(N-1)^2}{4}\ge\frac{(N-1)^2}{4}$, since $\coth r\ge 1$. Hence, for $N\ge2$,
$$
\int_{\hn}|\gradhn u|^2\dv \ge \frac{(N-1)^2}{4}\int_{\hn}u^2 \dv
\qquad \text{for all } u\in C_c^\infty(\hn\setminus\{x_0\}),
$$
and, by density, for all $u\in H^1(\hn)$.
 
\item[(ii)] \emph{Hardy inequality.} For $X=\frac{N-2}{2r}\,\partial_r$, formula \eqref{eq:radial-div} gives
$$
\mathrm{div}\,X-|X|^2=\frac{N-2}{2r}\Big[(N-1)\coth r-\frac{N}{2r}\Big]\ge\frac{(N-2)^2}{4r^2},
$$
since $\coth r\ge 1/r$. Hence, for $N\ge3$,
$$
\int_{\hn}|\gradhn u|^2\dv \ge \frac{(N-2)^2}{4}\int_{\hn}\frac{u^2}{r^2} \dv
\qquad \text{for all } u\in C_c^\infty(\hn\setminus\{x_0\}).
$$
\end{enumerate}
}
\end{remark}

\section*{Acknowledgments}
A.~Banerjee is supported by the Doctoral Fellowship of the Indian Statistical Institute, Delhi Centre. The research of D.~Ganguly was partially supported by the ANRF MATRICS Research Grant (MTR/2023/000331) and the ANRF Advanced Research Grant (ANRF/ARG/2025/000572/MS). The research of  P.~Roychowdhury is supported by the Seed Grant provided by the Indian Institute of Technology Hyderabad under Grant No.~SG/IITH/F391/2026-27/SG-230. The author, P. Roychowdhury, also gratefully acknowledges the hospitality extended by ISI Delhi during his visit, which was supported by the Collaborative Travel Grant (CTG) of IIT Hyderabad.

\section*{Declarations and data availability} 
The authors declare no conflict of interest. No new data were collected or generated during this research.

\section*{AI statement}
The strategy and arguments are entirely human-generated, and the paper does not contain any AI-generated text. AI tools were not used for any of the mathematical content, including proofs or proof ideas. The authors take full responsibility for the entire content of the paper. AI-based tools were used only for language-related assistance, such as spell-checking and minor grammatical corrections.

\end{document}